\documentclass[12pt,a4paper]{article}
\usepackage[left=26mm,right=26mm,top=27mm,bottom=28mm]{geometry}
\usepackage{amsmath,amssymb,amsthm,mathrsfs,booktabs,xcolor}
\usepackage{caption}
\usepackage{tikz}
\usetikzlibrary{arrows.meta}
\usepackage[hidelinks]{hyperref}
\hypersetup{pdftitle={Explicit bijections of Ramanujan congruences based on rank and crank},
pdfauthor={Mohan Li, Hongshu Lin and Wenston J.T. Zang},
pdfsubject={Dyson's rank, the Andrews-Garvan crank and the spt-function}}

\allowdisplaybreaks[1]

\newtheorem{theorem}{Theorem}[section]
\newtheorem{lemma}[theorem]{Lemma}
\newtheorem{prop}[theorem]{Proposition}
\newtheorem{cor}[theorem]{Corollary}
\numberwithin{equation}{section}
\numberwithin{figure}{section}
\numberwithin{table}{section}

\newcommand{\Marked}{\mathcal M}
\newcommand{\Equal}{\mathcal E}
\newcommand{\Below}{\mathcal D}
\newcommand{\Double}{\mathcal Q}
\newcommand{\A}{\mathcal A}
\newcommand{\B}{\mathcal B}
\newcommand{\C}{\mathcal C}
\newcommand{\F}{\mathcal F}
\newcommand{\PP}{\mathcal P}
\newcommand{\T}{\mathcal T}
\newcommand{\W}{\mathcal W}
\newcommand{\X}{\mathcal X}
\newcommand{\Z}{\mathbb Z}
\newcommand{\emp}{\varnothing}
\newcommand{\id}{\mathrm{id}}
\newcommand{\crk}{\operatorname{crank}}
\newcommand{\spt}{\operatorname{spt}}
\newcommand{\md}[1]{\ (\mathrm{mod}\ #1)}
\newcommand{\cen}[1]{\langle #1\rangle}
\newcommand{\doi}[2]{\href{https://doi.org/#1}{#2}}
\newcommand{\rulehead}[1]{\par\medskip\noindent\textbf{#1.}\enspace\ignorespaces}
\newcounter{exa}[section]
\newcommand{\examplehead}{\refstepcounter{exa}\rulehead{Example \thesection.\arabic{exa}}}
\newcommand{\YD}[2][.165]{\begin{tikzpicture}[x=#1cm,y=-#1cm,baseline=(current bounding box.center)]
\foreach \length [count=\r] in {#2}{
\foreach \j in {1,...,\length} {\draw[fill=gray!12,line width=.32pt] (\j,\r) rectangle ++(1,1);}}\end{tikzpicture}}

\begin{document}

\begin{center}
{\Large\bfseries Explicit bijections of Ramanujan congruences based\\[4pt]
on rank and crank\par}
\vspace{12pt}
Mohan Li$^{1}$, Hongshu Lin$^{2}$ and Wenston J.T. Zang$^{3}$\\[9pt]
$^{1,2,3}$School of Mathematics and Statistics, Northwestern Polytechnical University,
Xi'an 710072, P.R. China\\[5pt]
$^{1,2,3}$MOE Key Laboratory for Complexity Science in Aerospace,
Northwestern Polytechnical University, Xi'an 710072, P.R. China\\[5pt]
$^{1,2,3}$Xi'an-Budapest Joint Research Center for Combinatorics,
Northwestern Polytechnical University, Xi'an 710072, P.R. China\\[7pt]
$^1$jaylim@mail.nwpu.edu.cn, $^2$linhongshu@mail.nwpu.edu.cn,
$^3$zang@nwpu.edu.cn
\end{center}
\vspace{8pt}

\noindent\textbf{Abstract.}
Dyson's rank and the Andrews--Garvan crank divide the partitions of certain
integers into classes of equal size, and in this way they explain Ramanujan's
congruences for the partition function modulo $5$, $7$ and $11$. In this paper,
we construct explicit cycles which realize these equidistributions. For $m=5$
and $7$, we give a permutation of the partitions of $5n+4$ and $7n+5$,
respectively, which increases the rank by one modulo $m$ and whose orbits all
have length $m$. Conjugation reverses this permutation. For $m=5$, $7$ and
$11$, we give a permutation of the partitions of $5n+4$, $7n+5$ and $11n+6$,
respectively, which increases the crank by two modulo $m$ and whose orbits all
have length $m$. The first construction combines the row and column operations
of Dyson with a matching on even cycles, and the second construction uses two
sign-reversing involutions on colored partitions. By assigning a sign to each
color, we extend the second construction to all the residue classes of integers
modulo $5$, and we obtain bijective proofs of five identities of Garvan for the
crank. In particular, for the partitions of $5n+1$, we give a bijection from the
union of the crank classes $0$ and $1$ to two copies of the crank class $2$.
Moreover, combining the rank cycles and the crank cycles, we construct
five-cycles and seven-cycles on partitions with a marked smallest part. This
gives a proof of the congruences of Andrews for the spt-function modulo $5$ and
$7$. Finally, we extend the bijections between rank classes to other residue
classes of integers modulo $5$ and $7$. These bijections realize equalities of
Atkin and Swinnerton-Dyer, and they lead to cyclic proofs of congruences of
Garvan which relate the spt-function to the partition function.



\section{Introduction}\label{intro}

The objective of this paper is to construct explicit cycles which realize the
equidistribution of Dyson's rank and of the Andrews--Garvan crank in Ramanujan's
congruences for the partition function. Recall that a partition $\lambda$ of a
nonnegative integer $N$ is a finite weakly decreasing sequence of positive integers
$\lambda=(\lambda_1,\lambda_2,\ldots,\lambda_\ell)$ with sum $N$. We write
$|\lambda|=N$ and $\ell(\lambda)=\ell$. Let $\PP(N)$ denote the set of partitions of
$N$, and let $p(N)=\#\PP(N)$. Ramanujan~\cite{Ram1,Ram2} proved that, for $n\ge0$,
\begin{equation}\label{Ram}
 p(5n+4)\equiv0\md5,\quad\ p(7n+5)\equiv0\md7,\quad\ p(11n+6)\equiv0\md{11}.
\end{equation}

\begin{figure}[ht]
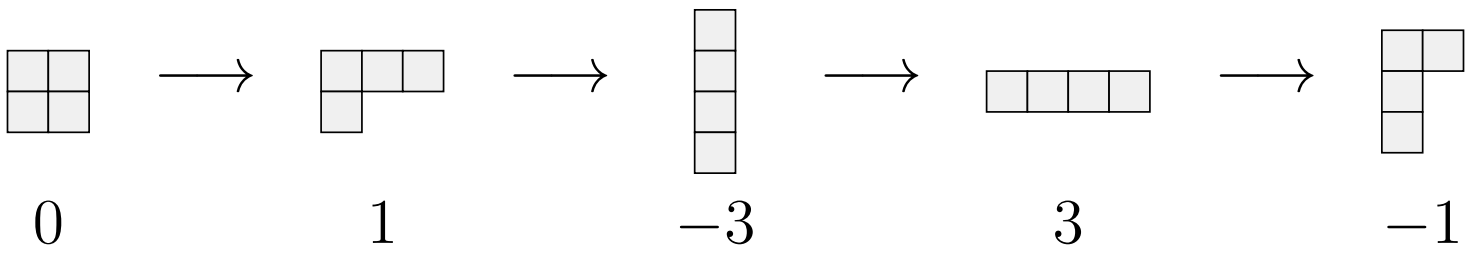

\centering
\begin{tabular}{ccccccccc}
\YD[.27]{2,2}&$\longrightarrow$&\YD[.27]{3,1}&$\longrightarrow$&\YD[.27]{1,1,1,1}&$\longrightarrow$&\YD[.27]{4}&$\longrightarrow$&\YD[.27]{2,1,1}\\[14pt]
$0$&&$1$&&$-3$&&$3$&&$-1$
\end{tabular}
\caption{The partitions of $4$, arranged in a cycle, and their ranks.}\label{fig:four}
\end{figure}

To give combinatorial interpretations of~\eqref{Ram}, Dyson~\cite{Dyson44} introduced
the rank of a partition. The rank of $\lambda$ is defined by
$r(\lambda)=\lambda_1-\ell(\lambda)$, that is, the largest part minus the number of
parts. Dyson~\cite{Dyson44} conjectured that the rank modulo $5$ and $7$ divides the
partitions of $5n+4$ and $7n+5$, respectively, into classes of equal size. This
conjecture was proved by Atkin and Swinnerton-Dyer~\cite{ASD}, who studied the
generating functions for the differences of the rank classes. For example, there are
five partitions of $4$, and their ranks represent every residue class modulo $5$
exactly once, see Figure~\ref{fig:four}.

In Figure~\ref{fig:four}, each arrow increases the rank by one modulo $5$, and we
return to the first partition after five steps. Stanton~\cite[OPAC-001]{Stanton} asked
for explicit cycles of this kind for the rank classes modulo $5$ and $7$. In this paper,
we construct such cycles for the rank, and we construct analogous cycles for the
Andrews--Garvan crank modulo $5$, $7$ and $11$.

The rank does not explain the third congruence in~\eqref{Ram}, of which an elementary
proof was given by Winquist~\cite{W}. For example, there are eleven partitions of $6$,
but both $(3,3)$ and $(4,1,1)$ have rank one. Dyson~\cite{Dyson44} therefore
hypothesized the existence of another statistic, which he called the crank. The crank
was first found by Garvan~\cite{Garvan88} for vector partitions, that is, for triples
$(D,P,M)$ of partitions in which the parts of $D$ are distinct. If such a triple has the
sign $(-1)^{\ell(D)}$ and the crank $\ell(P)-\ell(M)$, then the generating function is
\[
 \prod_{j\ge1}\frac{1-q^j}{(1-zq^j)(1-z^{-1}q^j)}.
\]
Andrews and Garvan~\cite{AG} discovered a statistic on ordinary partitions of $N>1$
with the same distribution. Let $\omega(\lambda)$ denote the number of ones in
$\lambda$. The crank of $\lambda$ is defined by
\begin{equation}\label{crank}
 \crk(\lambda)=
 \begin{cases}
 \lambda_1,&\text{if }\omega(\lambda)=0,\\[2pt]
 \#\{j:\lambda_j>\omega(\lambda)\}-\omega(\lambda),&\text{if }\omega(\lambda)>0.
 \end{cases}
\end{equation}

Throughout this paper, unless otherwise stated, let
\[
 m\in\{5,7,11\},\qquad (d_5,d_7,d_{11})=(4,5,6),\qquad N=mn+d_m,
\]
where $n\ge0$, and for $i\in\Z/m\Z$ define
\begin{equation}\label{classes}
\begin{aligned}
 \A_i&=\{\lambda\in\PP(N):r(\lambda)\equiv i\md m\},\\
 \B_i&=\{\lambda\in\PP(N):\crk(\lambda)\equiv i\md m\}.
\end{aligned}
\end{equation}
Then each class $\A_i$ contains $p(N)/m$ partitions for $m=5,7$ by~\cite{ASD}, and
each class $\B_i$ contains $p(N)/m$ partitions for $m=5,7,11$ by~\cite{AG}. For
further results on the rank and the crank, see, for example, Atkin and
Garvan~\cite{AtG}, Bringmann and Ono~\cite{BO}, Dyson~\cite{Dyson69,Dyson89} and Ji
and Zang~\cite{JZ}.

Conjugation yields the symmetry between $\A_i$ and $\A_{-i}$, but it does not compare
two adjacent classes. Garvan, Kim and Stanton~\cite{GKS} introduced statistics defined
in terms of $t$-cores which also explain~\eqref{Ram}. Moreover, they constructed explicit
actions of dihedral groups of order $2m$ in which a rotation increases the
corresponding statistic by one modulo $m$. But a cycle for a core statistic need
not visit the residue classes of the rank or of the crank~\eqref{crank}.

We now state the main results of this paper. Let $C$ denote conjugation, that is,
$C\lambda=\lambda'$. The first result is concerned with the rank.

\begin{theorem}\label{rankth}
Let $m=5$ or $7$, and let $N=mn+d_m$ with $n\ge0$. There is an explicit
permutation $S$ of $\PP(N)$ such that for $i\in\Z/m\Z$,
\begin{equation}\label{Srel}
 S(\A_i)=\A_{i+1},\qquad S^m=\id,\qquad CSC=S^{-1}.
\end{equation}
Moreover, every orbit of $S$ has length $m$, and the involution $CS$ has as many
fixed points as conjugation.
\end{theorem}

By~\eqref{Srel}, we see that the maps $S$ and $C$ generate an action of the dihedral
group of order $2m$ on $\PP(N)$. For $m=5$ and $N=4$, the permutation $S$ is the cycle in
Figure~\ref{fig:four}. The next theorem covers all three moduli.

\begin{theorem}\label{main}
Let $m=5$, $7$ or $11$, and let $N=mn+d_m$ with $n\ge0$. For $i\in\Z/m\Z$, there
is an explicit bijection
\[
 \Phi_i:\B_i\longrightarrow\B_{i+2}.
\]
These bijections determine a permutation $T_c$ of $\PP(N)$ such that
$T_c(\B_i)=\B_{i+2}$ for $i\in\Z/m\Z$ and every orbit of $T_c$ has length $m$.
\end{theorem}

For example, for $m=5$ and $N=4$, the permutation $T_c$ is given by
\[
 (3,1)\longrightarrow(2,2)\longrightarrow(4)\longrightarrow(1,1,1,1)
 \longrightarrow(2,1,1)\longrightarrow(3,1),
\]
where the cranks of the first five partitions are $0,2,4,-4,-2$, respectively. Since
$2$ is a unit modulo $m$, the power $T_c^{(m+1)/2}$ is a permutation which increases
the crank by one modulo $m$.

It is clear that each orbit of $S$ contains exactly one partition from each class $\A_i$,
and that each orbit of $T_c$ contains exactly one partition from each class $\B_i$.
Counting the orbits, we recover the equidistribution of the rank for $m=5,7$ and of the
crank for $m=5,7,11$, and hence the congruences~\eqref{Ram}.

We next consider the crank modulo $5$ when $N$ is not necessarily of the form $5n+4$. Let
$\B_i=\B_i(N)$ be defined by~\eqref{classes} with $m=5$, and let $M_i=M_i(N)=\#\B_i(N)$. Here
we use the crank~\eqref{crank} of ordinary partitions with the convention that
$\crk(\emp)=0$. Garvan~\cite[(1.27) and (1.40)--(1.43)]{Garvan88} found five identities for
the crank of vector partitions modulo $5$. By the result of Andrews and
Garvan~\cite{AG}, these identities also hold for the numbers $M_i(N)$ when $N>1$. The following
theorem shows that they can be realized by explicit bijections.

\begin{theorem}\label{five}
For $N=5n+a$ with $n\ge0$ and $0\le a\le4$, the following identities hold.
Each identity is realized by the indicated bijection, where the indices are taken
modulo $5$.
\begin{equation}\label{fiveeq}
\begin{array}{@{}cll@{}}
\toprule
 N&\text{Identity}&\text{Bijection}\\
\midrule
 5n&M_1=M_2&\B_1\longrightarrow\B_2\\
 5n+1&M_0+M_1=2M_2&\B_0\sqcup\B_1\longrightarrow\B_2\times\{0,1\}\\
 5n+2&M_0=M_1&\B_0\longrightarrow\B_1\\
 5n+3&M_0=M_2&\B_0\longrightarrow\B_2\\
 5n+4&M_0=M_1=M_2=M_3=M_4&\B_i\longrightarrow\B_{i+2}\quad(i\in\Z/5\Z)\\
\bottomrule
\end{array}
\end{equation}
\end{theorem}

The last row of~\eqref{fiveeq} recovers the case $m=5$ of Theorem~\ref{main}. In
particular, it gives both $M_0=M_1$ and $M_1=M_2$ without using the symmetry of the
crank. In the second row, the label $0$ or $1$ distinguishes the two copies of each
partition in $\B_2$. For example, when $N=6$, we have $(M_0,M_1,M_2)=(1,3,2)$, and the four
images are given at the end of Section~\ref{fiveproof}.

We now return to the case $m=5,7$ and $N=mn+d_m$, and apply the cycles of $S$ and $T_c$ to
the spt-function. Andrews~\cite{Andrews} defined $\spt(N)$ to be the total number of
occurrences of the smallest part in the partitions of $N$. For example, $\spt(4)=10$. He
also proved that $\spt(5n+4)$ is divisible by $5$ and that $\spt(7n+5)$ is divisible by
$7$. Let $\nu(\lambda)$ denote the multiplicity of the smallest part of $\lambda$. We number
its occurrences from top to bottom, and write $\lambda[u]$ for the partition $\lambda$ with the
$u$-th occurrence marked. Define
\[
 \Marked_N=\{\lambda[u]:\lambda\in\PP(N),\ 1\le u\le\nu(\lambda)\},
 \qquad \#\Marked_N=\spt(N).
\]
For example, $(2,1^2)[1]$ and $(2,1^2)[2]$ are distinct elements of $\Marked_4$.
Andrews, Garvan and Liang~\cite{AGL} gave combinatorial interpretations of the congruences of
Andrews by means of an spt-crank on vector partitions. Andrews, Dyson and
Rhoades~\cite{ADR} asked for a statistic on marked partitions, and Chen, Ji and
Zang~\cite{CJZ1} gave such a statistic by using doubly marked partitions. Using their
bijection, we obtain the following consequence of Theorem~\ref{rankth} and
Theorem~\ref{main}.

\begin{cor}\label{markedcor}
Let $m=5$ or $7$ and $N=mn+d_m$ with $n\ge0$. The rank cycles of $S$ and the
crank cycles of $T_c$ determine an explicit permutation $\Omega_m$ of $\Marked_N$
and a decomposition $\Marked_N=\bigsqcup_{i=0}^{m-1}\C_i$ such that
\begin{equation}\label{markrel}
 \Omega_m(\C_i)=\C_{i+1},\qquad \Omega_m^m=\id,\qquad
 \#\C_i=\frac{\spt(N)}{m},
\end{equation}
where the indices are read modulo $m$. Each orbit has length $m$ and meets
each class exactly once. In particular,
\begin{equation}\label{andrewsmarked}
 \spt(5n+4)\equiv0\pmod5,\qquad \spt(7n+5)\equiv0\pmod7.
\end{equation}
\end{cor}

The construction of $\Omega_m$ starts with the pairs of equal rows of a Ferrers diagram, where
the same row may be chosen twice. By the crank cycles, we arrange all such pairs in rows of
$m$ entries. By the rank cycles, we divide the pairs which lie strictly below the Durfee
square into blocks of $m$. We move each block into a single row and delete that row. Then the
remaining entries are in one-to-one correspondence with the marked partitions, and reading each
remaining row cyclically we obtain $\Omega_m$. This proves~\eqref{andrewsmarked} directly.

The bijections between rank classes can also be extended to integers which are not of the
form $mn+d_m$. For $m=5,7$ and any positive integer $N$, let $\A_i$ be defined
by~\eqref{classes}. Atkin and Swinnerton-Dyer~\cite{ASD} proved equalities between the sizes
of certain rank classes when $N\not\equiv d_m\pmod m$. By allowing more general parameters
in the construction of $S$, we obtain bijections which realize these equalities.

\begin{theorem}\label{more}
For each positive integer $N$ of the indicated form, there are explicit
bijections between the following classes of partitions of $N$. For $m=5$,
\[
\begin{array}{ll}
 N=5n+1&\A_1\to\A_2,\\
 N=5n+2&\A_0\to\A_2,
\end{array}
\]
and for $m=7$,
\[
\begin{array}{ll@{\qquad}ll}
 N=7n&\A_2\to\A_3,& N=7n+3&\A_0\to\A_2,\ \A_1\to\A_3,\\
 N=7n+1&\A_1\to\A_2,\ \A_1\to\A_3,& N=7n+4&\A_0\to\A_1,\ \A_0\to\A_3,\\
 N=7n+2&\A_0\to\A_3,& N=7n+6&\A_0\sqcup\A_1\to\A_2\sqcup\A_3.
\end{array}
\]
\end{theorem}

Theorem~\ref{more} has the following consequence for the spt-function.

\begin{cor}\label{gar}
Let $m=5$ or $7$, and let $N$ be a positive integer such that $1-24N$
is either divisible by $m$ or a quadratic nonresidue modulo $m$. Then
\begin{equation}\label{garcong}
 12\spt(N)+(24N-1)p(N)\equiv0\pmod m.
\end{equation}
\end{cor}

To be specific, in addition to~\eqref{andrewsmarked}, we have for $n\ge0$,
\begin{align*}
 \spt(5n+1)&\equiv p(5n+1)\pmod5,& \spt(5n+2)&\equiv-p(5n+2)\pmod5,\\
 \spt(7n+1)&\equiv p(7n+1)\pmod7,& \spt(7n+3)&\equiv-3p(7n+3)\pmod7,\\
 \spt(7n+4)&\equiv 2p(7n+4)\pmod7.
\end{align*}
The congruence~\eqref{garcong} is due to Garvan~\cite[Theorem~2.1]{Garvan10}, who also proved
its analogue modulo $13$. For $m=5,7$, the bijections in Theorem~\ref{more} allow us to group
the objects themselves. We obtain the following result.

\begin{cor}\label{copies}
Let $m,N$ be as in Corollary~\ref{gar}, and let $0\le c<m$ satisfy
$12c\equiv24N-1\pmod m$. There is an explicit permutation of
\begin{equation}\label{copiesset}
 \Marked_N\sqcup\bigl(\PP(N)\times\{1,\ldots,c\}\bigr)
\end{equation}
all of whose orbits have length $m$.
\end{cor}

Counting the orbits, we recover~\eqref{garcong}. We note that the crank is not needed for
Corollary~\ref{copies}. In particular, when $N=mn+d_m$, we have $c=0$, and so the rank cycles
alone give a permutation of $\Marked_N$ whose orbits all have length $m$.

Let us give a brief outline of the constructions, all of which rely on the involution
principle of Garsia and Milne~\cite{GM}. For the rank, let $\kappa=(m-1)/2$. For
$1\le v\le\kappa$, we construct a bijection $U_v$ between two unions of $v$ consecutive
rank classes by iterating two sign-reversing maps $J$ and $K$ on a finite set of states.
The map $J$ is a threshold version of the symmetry of Dyson~\cite{Dyson69}, which deletes a
row of a partition and inserts a column, or vice versa. By a congruence argument, we show
that $J$ is defined on every state. From the bijections $U_v$, we deduce a bipartite graph
on $\A_0\sqcup\A_\kappa$ whose components are even cycles. A canonical perfect matching on
these cycles leads to bijections from $\A_0$ to all rank classes, from which $S$ is
assembled.

For the crank in Theorem~\ref{main}, we encode each partition of $N$ by two signed states,
one for each sign, in a finite set $\X_N$ of colored partitions. We construct a
sign-reversing involution $R$ on $\X_N$ and a sign-reversing partial involution $L$ on
$\X_N$ which is undefined exactly on the encodings. Both maps preserve the total weight and a
color in $\Z/m\Z$. Iterating $R$ and $L$ alternately, we pair the encodings of opposite signs
with the same color. The hypothesis $N=mn+d_m$ is needed only for the last rule in the
definition of $R$, where it is used through the quadratic residues modulo $m$. Neither
construction makes use of the equidistribution that it proves. To prove Theorem~\ref{five}, we
restrict the set of colors and modify the last rule of each involution. The resulting paths
reverse a sign which depends on both the original sign and the color.

This paper is organized as follows. In Section~\ref{results}, we recall the involution
principle. Sections~\ref{threshold}--\ref{rankexamples} are devoted to the rank. We give a
threshold version of Dyson's symmetry in Section~\ref{threshold}, construct the bijections
$U_v$ in Section~\ref{intervals}, prove Theorem~\ref{rankth} in Section~\ref{cycles}, and give
examples in Section~\ref{rankexamples}. Sections~\ref{states}--\ref{crankexamples} are devoted
to the crank. We introduce the signed states and three local moves in Sections~\ref{states}
and~\ref{tools}, and construct $R$ and $L$ in Sections~\ref{right} and~\ref{left}. Then we
prove Theorem~\ref{main} in Section~\ref{finish}, and give examples in
Section~\ref{crankexamples}. In Section~\ref{fiveproof}, we prove Theorem~\ref{five} by
assigning weights to the colors. In Section~\ref{marked}, we construct $\Omega_m$ and prove
Corollary~\ref{markedcor}. In Section~\ref{other}, we prove Theorem~\ref{more},
Corollary~\ref{gar} and Corollary~\ref{copies}. Section~\ref{conclusion} contains some
concluding remarks, and numerical verifications are collected in Appendix~\ref{appendix}.

\section{Preliminaries}\label{results}

In this section, we fix some notation and recall the involution principle. We use $\lambda\uplus\mu$ for the multiset union of the parts of two partitions $\lambda$ and
$\mu$. Exponents denote repeated parts, so that $(3,2^2,1)$ stands for $(3,2,2,1)$. The empty
partition is denoted by $\emp$, and its width, length and rank are defined to be zero. The
subscripts of the classes $\A_i$ and $\B_i$ in~\eqref{classes} are read modulo $m$.
Calligraphic letters denote classes of partitions, whereas the ordinary letter $A_j$ will
denote a single colored partition. Maps are composed from right to left.

By a partial involution on a set we mean an involution defined on a specified
subset, called its domain. We need the following version of the involution
principle.

\begin{lemma}\label{paths}
Let $U$ be a fixed-point-free involution on a finite set, and let $V$ be a
fixed-point-free partial involution on the same set. Starting with an element
outside $\operatorname{dom}V$, apply $U,V,U,V,\ldots$ until $V$ is undefined. This
procedure terminates and pairs the elements outside $\operatorname{dom}V$ by paths
of odd length.
\end{lemma}

\begin{proof}
Consider the graph with one undirected edge for each two-cycle of $U$ and one
undirected edge for each two-cycle of $V$, where parallel edges of different types
are retained. Every vertex is incident with exactly one $U$-edge and at most one
$V$-edge. Hence a component containing a vertex of degree one is a finite path.
The edges of this path alternate, and its first and last edges are both of type
$U$. Thus the path has odd length. Starting with the opposite endpoint, we
traverse the same path in the reverse direction. This completes the proof.
\end{proof}

If $U$ and $V$ both reverse a sign, then the two endpoints of such a path have
opposite signs, since the length of the path is odd.

We also need a cancellation procedure. Let $f:X\to Y$ be a
bijection between two finite sets. For $x\in X\setminus Y$, we iterate $f$ starting
with $x$ until the image is not in $X$. A repetition would force $x$ to be a later
image, since $f$ is injective, and this contradicts $x\notin Y$. Hence the
procedure terminates at an element of $Y\setminus X$, and the iteration of
$f^{-1}$ retraces the path. This defines a bijection
\begin{equation}\label{cancel}
 \overline f:X\setminus Y\longrightarrow Y\setminus X.
\end{equation}

\section{A threshold version of Dyson's symmetry}\label{threshold}

In this section, we give a threshold version of the symmetry of Dyson~\cite{Dyson69}. We consider
pairs $(\lambda,s)$, where $\lambda$ is a partition and $s$ is an integer,
called the threshold. The following row--column move on these pairs changes the size of the partition, and the threshold
records this change.

\begin{figure}[ht]
\centering
\begin{tikzpicture}[x=.36cm,y=-.36cm]
\foreach \a/\b in {0/5,1/3,2/3,3/1}{
\foreach \c in {1,...,\b}{\draw[fill=white] (\c,\a) rectangle ++(1,1);}}
\foreach \c in {1,...,5}{\draw[fill=gray!45] (\c,0) rectangle ++(1,1);}
\foreach \a/\b in {0/4,1/4,2/2,3/1}{
\foreach \c in {1,...,\b}{\draw[fill=white] (12+\c,\a) rectangle ++(1,1);}
\draw[fill=gray!45] (13,\a) rectangle ++(1,1);}
\draw[<->,thick] (7,2)--node[above]{$\Theta$}(12,2);
\node at (3.5,5.3){$(5,3^2,1),\ s=0$};
\node at (15,5.3){$(4^2,2,1),\ s=3$};
\end{tikzpicture}
\caption{The pairing $\Theta$ for $\mu=(3^2,1)$, $i=5$ and $j=4$.}\label{fig:theta}
\end{figure}
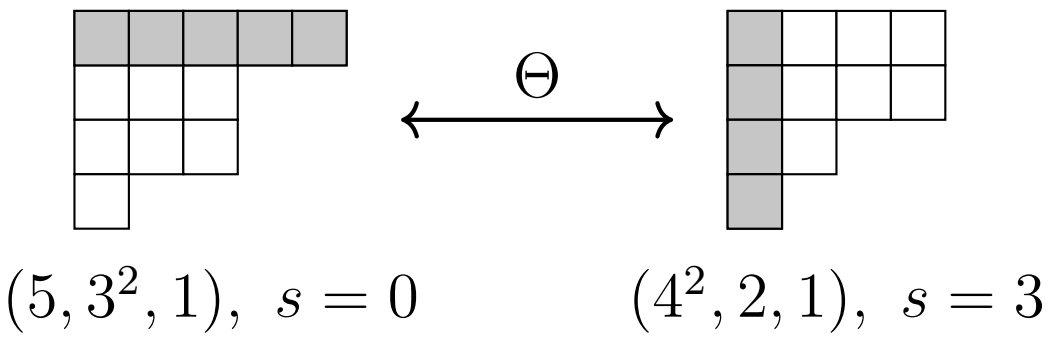

For a partition $\mu$ with $\mu_1\le i$ and $\ell(\mu)\le j$, let $H_i\mu$ be the
partition obtained from $\mu$ by adding a top row of length $i$. Similarly, let $V_j\mu$ be
the partition obtained from $\mu$ by adding a left column of height $j$. Adding a row
or a column of length zero has no effect. For $i,j\ge0$, define the pairing
\begin{equation}\label{theta}
 \Theta:\quad (H_i\mu,\,i-j-1)\longleftrightarrow(V_j\mu,\,i-j+2).
\end{equation}
Figure~\ref{fig:theta} gives an example for $\mu=(3^2,1)$, $i=5$ and $j=4$.

\begin{lemma}\label{thetaL}
Every pair $(\lambda,s)$ occurs exactly once in~\eqref{theta}, except for
$(\emp,0)$ and $(\emp,1)$, which do not occur. On the domain of $\Theta$, the pairs
on the left-hand side of~\eqref{theta} are characterized by $r(\lambda)\ge s$, and
the pairs on the right-hand side are characterized by $r(\lambda)<s$.
\end{lemma}

\begin{proof}
Let $\lambda$ be a nonempty partition. If $(\lambda,s)$ occurs on the left-hand
side of~\eqref{theta}, then $i=\lambda_1$ and $\mu$ is obtained from $\lambda$ by
deleting the first row. The integer $j=i-s-1$ is required to satisfy
$j\ge\ell(\lambda)-1$, which is equivalent to $r(\lambda)\ge s$. If $(\lambda,s)$
occurs on the right-hand side, then $j=\ell(\lambda)$ and $\mu$ is obtained from
$\lambda$ by deleting the first column. The condition $i=j+s-2\ge\lambda_1-1$ is
equivalent to $r(\lambda)<s$. For the empty partition, an occurrence on the
left-hand side requires $j=-s-1\ge0$, and an occurrence on the right-hand side
requires $i=s-2\ge0$. This yields the two exceptions and the uniqueness.
\end{proof}

We say that $\Theta$ is an \emph{up move} on $(\lambda,s)$ if $r(\lambda)\ge s$, and
a \emph{down move} if $r(\lambda)<s$. The effects of the two moves are given in
Table~\ref{tab:theta}. For $\lambda=\emp$ we use the width zero and omit the
deletion. In particular, $\Theta(\emp,-1)=(\emp,2)$.

\begin{table}[ht]
\centering\small
\begin{tabular}{@{}lllcc@{}}\toprule
Move&Deletion&Insertion&Threshold&Change of size\\\midrule
Up&first row&column of height $\lambda_1-s-1$&$s+3$&$-(s+1)$\\
Down&first column&row of length $\ell(\lambda)+s-2$&$s-3$&$s-2$\\\bottomrule
\end{tabular}
\caption{The up move and the down move.}\label{tab:theta}
\end{table}

The two exceptional pairs $(\emp,0)$ and $(\emp,1)$ are precisely the zeros of the function
\[
 \Pi(\lambda,s)=6|\lambda|+s(s-1).
\]
In the next section, we shall exclude them by showing that $\Pi(\lambda,s)\not\equiv0\pmod m$
for all pairs under consideration. The empty partition itself is not excluded.

\section{Bijections between intervals of rank classes}\label{intervals}

Throughout Sections~\ref{intervals}--\ref{rankexamples}, we assume that $m=5$ or $7$. Let
$\kappa=(m-1)/2$ and $\Lambda=\kappa+2=d_m$. Then we have $2\Lambda=m+3$ and
$\kappa<\Lambda<6$. For an integer $x$, let $\cen{x}$ denote the representative of $x$ modulo
$m$ in the interval $[-\kappa,\kappa]$. Fix an integer $v$ with $1\le v\le\kappa$, and let
\begin{equation}\label{beta}
 \beta=\cen{-4v}.
\end{equation}
Clearly, $\beta\neq0$. For a partition $\lambda$ and an integer $x$, define the integers
$g(\lambda,x)$ and $j_x(\lambda)$ by
\[
 g(\lambda,x)=2r(\lambda)+x-1,\qquad
 2j_x(\lambda)\equiv g(\lambda,x)\pmod m,\qquad 0\le j_x(\lambda)<m.
\]
Note that $j_x(\lambda)$ depends only on the residue of $x$ modulo $m$. For fixed
$x$, the inequality $j_x(\lambda)<v$ selects $v$ consecutive rank classes. The
objective of this section is to prove the following proposition.

\begin{prop}\label{Uv}
For $1\le v\le\kappa$, there is an explicit bijection
\[
 U_v:\{\lambda\in\PP(N):j_\beta(\lambda)<v\}
 \longrightarrow\{\lambda\in\PP(N):j_{-\beta}(\lambda)<v\}.
\]
\end{prop}

We shall define a finite set of states and two sign-reversing maps $J$ and $K$ on this set. The
bijection $U_v$ is then obtained by applying Lemma~\ref{paths} to $J$ and $K$.

\subsection{The set of states}\label{sub:states}

Let $z=(z_1,\ldots,z_c)$ be a possibly empty list of positive integers. Set
$a_0=|\beta|$ and $a_i=|\cen{z_i}|$ for $1\le i\le c$. We say that the list $z$ is
\emph{admissible} if for $1\le i\le c$,
\[
 z_i>\kappa,\qquad m\nmid z_i,\qquad z_i\equiv\pm a_{i-1}\pmod{2\Lambda}.
\]
Write $a(z)=a_c$ and
\begin{equation}\label{Ez}
 E(z)=4\Lambda N+\beta^2-\sum_{i=1}^c(z_i^2-a_i^2).
\end{equation}
Since each $a_i$ lies between $1$ and $\kappa$, the integers $a_i$, $-a_i$, $0$ and
$\Lambda$ are pairwise distinct modulo $2\Lambda$.

A \emph{state} $Y=(\lambda,x,w,d,z)$ consists of a partition $\lambda$, three
integers $x,w,d$ and an admissible list $z$ satisfying the following four
conditions:
\begin{align}
 x&\equiv\pm a(z)\pmod{2\Lambda},\label{Y1}\\
 w&\equiv 0\ \text{or}\ 2v\pmod m,\qquad w\equiv x-1\pmod 2,\label{Y2}\\
 d&\ge0\ \text{if }w\ge0,\qquad d\le0\ \text{if }w<0,\label{Y3}\\
 E(z)&=4\Lambda|\lambda|+x^2+2\Lambda d(w-x+3d).\label{Y4}
\end{align}
When $d=0$, we impose the additional boundary condition
\begin{equation}\label{boundary}
 0\le w\le g(\lambda,x)\qquad\text{or}\qquad g(\lambda,x)<w<0 .
\end{equation}
The threshold of $Y$ is defined to be the integer
\begin{equation}\label{thres}
 s=\frac{w+1-x}2+3d.
\end{equation}

\begin{lemma}\label{finite}
There are only finitely many states.
\end{lemma}

\begin{proof}
The right-hand side of~\eqref{Y4} can be written as
\begin{equation}\label{positive}
 4\Lambda|\lambda|+(x-\Lambda d)^2+2\Lambda wd+\Lambda(6-\Lambda)d^2 .
\end{equation}
By~\eqref{Y3}, all terms in~\eqref{positive} are nonnegative, and the coefficient of
$d^2$ is positive since $\Lambda<6$. Hence $E(z)\ge0$. Since each $z_i^2-a_i^2$ is a
positive integer, both the length of $z$ and the entries of $z$ are bounded. For
fixed $z$, the expression~\eqref{positive} bounds $|\lambda|$, $d$ and $x$. It also
bounds $w$ when $d\neq0$, and when $d=0$, the integer $w$ is bounded
by~\eqref{boundary}.
\end{proof}

By the following lemma, the pairing $\Theta$ can be applied to every state.

\begin{lemma}\label{nonsquare}
Every state satisfies
\begin{equation}\label{nonsq}
 (3x+w)^2+12\,\Pi(\lambda,s)\equiv12\beta^2+4w^2\pmod m .
\end{equation}
In particular, $\Pi(\lambda,s)\not\equiv0\pmod m$.
\end{lemma}

\begin{proof}
We have $2\Lambda\equiv3$, $4\Lambda N\equiv(2\Lambda)^2\equiv9$ and
$z_i^2\equiv a_i^2$ modulo $m$. It follows from~\eqref{Y4} that
\begin{equation}\label{nonsq1}
 6|\lambda|+x^2+3d(w-x+3d)\equiv9+\beta^2\pmod m.
\end{equation}
Since $2s-1=w-x+6d$, we find that
\begin{equation}\label{nonsq2}
 4\,\Pi(\lambda,s)=24|\lambda|+(w-x)^2+12d(w-x+3d)-1.
\end{equation}
Eliminating $|\lambda|$ from~\eqref{nonsq1} and~\eqref{nonsq2} gives
\[
 4\,\Pi(\lambda,s)+1-(w-x)^2+4x^2\equiv36+4\beta^2\pmod m.
\]
Multiplying both sides by three and using the identity
\[
 12x^2-3(w-x)^2=(3x+w)^2-4w^2,
\]
we obtain~\eqref{nonsq}, since the remaining constant $105$ vanishes modulo both $5$
and $7$.

Suppose that $\Pi(\lambda,s)\equiv0\pmod m$. Then the right-hand side
of~\eqref{nonsq} is a square modulo $m$. By~\eqref{beta} and~\eqref{Y2}, it is
congruent to either $12(4v)^2$ or $13(4v)^2$, and $4v$ is a unit modulo $m$. Hence
$12$ or $13$ is a square modulo $m$. But $12$ and $13$ are congruent to $2$ and $3$
modulo $5$, and to $5$ and $6$ modulo $7$, whereas the squares are $0,1,4$ modulo
$5$ and $0,1,2,4$ modulo $7$. This is a contradiction, which completes the proof.
\end{proof}

\subsection{The involution \texorpdfstring{$J$}{J}}\label{sub:J}

Let $Y=(\lambda,x,w,d,z)$ be a state with threshold $s$, and set
$(\mu,s^*)=\Theta(\lambda,s)$. This is well defined, since Lemma~\ref{nonsquare}
rules out the two exceptional pairs in Lemma~\ref{thetaL}. Define
\[
 J(Y)=(\mu,x,w,d^*,z),\qquad
 d^*=\begin{cases}d+1,&\text{if }r(\lambda)\ge s,\\d-1,&\text{if }r(\lambda)<s.\end{cases}
\]

We proceed to show that $J$ is an involution on the set of states. The threshold of
$J(Y)$ given by~\eqref{thres} is $s\pm3$, which agrees with $s^*$. In an up move, the
change of the right-hand side of~\eqref{Y4} equals
\[
 -4\Lambda(s+1)+2\Lambda(w-x+6d+3)=0,
\]
and the down move is the reverse of the up move. The conditions~\eqref{Y1}
and~\eqref{Y2} are unchanged.

It remains to verify~\eqref{Y3} and~\eqref{boundary}. When $d=0$, we have
\[
 2(r(\lambda)-s)=g(\lambda,x)-w .
\]
Thus the boundary condition~\eqref{boundary} forces an up move when $w\ge0$ and a down
move when $w<0$. The new value of $d$ is $1$ in the former case and $-1$ in the
latter case. When $d\neq0$, one step cannot pass through zero. Assume that the new
value of $d$ is zero. By Lemma~\ref{thetaL}, the next move is an up move when $w\ge0$ and a
down move when $w<0$. This is exactly the condition~\eqref{boundary}. Hence $J$ is an
involution on the set of all states.

\subsection{The partial involution \texorpdfstring{$K$}{K}}\label{sub:K}

We first consider the possible values of $w$ when $d=0$. Let $\W(\lambda,x)$ be the
set of integers $w$ satisfying~\eqref{Y2} and~\eqref{boundary}. For an integer $w$
satisfying~\eqref{Y2}, define its partner by
\[
 w^*=\begin{cases}w+2v,&\text{if }w\equiv0\pmod m,\\
 w-2v,&\text{if }w\equiv2v\pmod m.\end{cases}
\]
The integers $w$ and $w^*$ have the same parity. Moreover, they lie on the same side
of zero, where zero is counted as nonnegative. Indeed, the smaller one is a multiple
$u$ of $m$ and the larger one is $u+2v$, where $0<2v<m$.

\begin{lemma}\label{partner}
If $j_x(\lambda)<v$, then exactly one integer in $\W(\lambda,x)$ has its partner
outside $\W(\lambda,x)$. This integer is given by
\[
 w^\circ(\lambda,x)=
 \begin{cases}u,&\text{if }u\ge0,\\u+2v,&\text{if }u<0,\end{cases}
\]
where $u=g(\lambda,x)-2j_x(\lambda)$. If $j_x(\lambda)\ge v$, then there is no such
integer.
\end{lemma}

\begin{proof}
Write $g=g(\lambda,x)$. A pair $\{u,u+2v\}$ of partners is separated by the
boundary if and only if $u\le g<u+2v$, where $u\equiv g\pmod2$. The integer of this
pair that belongs to $\W(\lambda,x)$ is the smaller one on the nonnegative side and
the larger one on the negative side. Since $u\equiv0\pmod m$, the integer $(g-u)/2$
must be equal to $j_x(\lambda)$ and must lie in $[0,v-1]$. Conversely, the integer
$u=g-2j_x(\lambda)$ has the required properties whenever $j_x(\lambda)<v$.
\end{proof}

For example, let $m=7$, $v=3$ and let $x$ be odd, so that $w$ is even. If $g(\lambda,x)=16$, then $\W(\lambda,x)=\{0,6,14\}$.
The partners $0$ and $6$ both occur, whereas the partner $20$ of $14$ does not, and so $w^\circ(\lambda,x)=14$. If
$g(\lambda,x)=-10$, then $\W(\lambda,x)=\{-8\}$ and $w^\circ(\lambda,x)=-8$.

We now define $K$. We keep the partition $\lambda$ fixed and apply the first
applicable rule in the following list.
\begin{description}\setlength{\itemsep}{2pt}
\item[(K1)] If $d\ne0$, replace $x$ by $2\Lambda d-x$.
\item[(K2)] If $d=0$ and $w^*\in\W(\lambda,x)$, replace $w$ by $w^*$.
\item[(K3)] If $m\mid x$, replace $x$ by $-x$.
\item[(K4)] If $|x|>\kappa$, append $|x|$ to $z$ and replace $x$ by $\cen{x}$.
\item[(K5)] If $z$ is nonempty, remove its last entry $u$ and replace $x$ by the
unique member of $\{u,-u\}$ which is congruent to $x$ modulo $m$.
\end{description}
In (K3)--(K5), we also replace $w$ by $w^\circ(\lambda,x^*)$, where $x^*$ is the new
value of $x$. If no rule applies, then $K$ is undefined on this state, and the state
is said to be \emph{terminal}. The replacement of $w$ is well defined. Indeed, when
(K1) and (K2) do not apply, we have $w=w^\circ(\lambda,x)$ and $j_x(\lambda)<v$. Since
$x^*\equiv x\pmod m$, it follows that $j_{x^*}(\lambda)=j_x(\lambda)<v$, and hence
Lemma~\ref{partner} applies.

\begin{lemma}\label{Kinv}
The map $K$ is a partial involution on the set of states. The terminal states are
exactly the states
\begin{equation}\label{rankend}
 (\lambda,x,w^\circ(\lambda,x),0,\emp),\qquad
 x\in\{\beta,-\beta\},\quad \lambda\in\PP(N),\quad j_x(\lambda)<v,
\end{equation}
where $\emp$ stands for the empty list.
\end{lemma}

\begin{proof}
The rule (K1) preserves the parity of $x$, interchanges the two signs in~\eqref{Y1},
and fixes the term $(x-\Lambda d)^2$ in~\eqref{positive}. The rule (K2) is an involution
by the definition of the partner, and $w$ does not occur in~\eqref{Y4} when $d=0$. For
the rules (K3)--(K5), the condition~\eqref{Y4} reduces to
\begin{equation}\label{Y4zero}
 4\Lambda|\lambda|+x^2=E(z).
\end{equation}
The rule (K3) preserves~\eqref{Y4zero}, reverses the sign in~\eqref{Y1}, and is its own
inverse.

We next show that (K4) and (K5) are inverse to each other. In (K4), the integer
$u=|x|>\kappa$ is prime to $m$ and satisfies $u\equiv\pm a(z)\pmod{2\Lambda}$, so $u$ is
an admissible new entry. The new value $x^*=\cen{x}$ satisfies
$1\le|x^*|=|\cen{u}|\le\kappa$, and hence~\eqref{Y1} holds for the longer list. Both
$E(z)$ and $x^2$ decrease by $u^2-\cen{u}^2$. For the resulting state, (K5) is the first
applicable rule, and it recovers the sign of the original $x$ from its residue modulo
$m$.

Conversely, in (K5), the inequality $|x|\le\kappa<\Lambda$ together with~\eqref{Y1}
forces $|x|=a(z)=|\cen{u}|$. Exactly one of $u$ and $-u$ is congruent to $x$ modulo $m$,
since $m$ is odd and $m\nmid u$. The admissibility of the removed entry
implies~\eqref{Y1} for the shorter list. Both sides of~\eqref{Y4zero} increase by
$u^2-\cen{u}^2$, and (K4) restores the entry $u$ and the original $x$. In both
directions, the choice of $w$ keeps (K2) inapplicable.

It remains to determine the terminal states. No rule applies if and only if $d=0$,
$w=w^\circ(\lambda,x)$, $|x|\le\kappa$, $m\nmid x$ and $z$ is empty. In this case,
\eqref{Y1} gives $x=\pm\beta$, and~\eqref{Y4zero} becomes
$4\Lambda|\lambda|+x^2=4\Lambda N+\beta^2$, which yields $|\lambda|=N$. Conversely, every
state in~\eqref{rankend} is terminal. This completes the proof.
\end{proof}

\subsection{The sign and the proof of Proposition \ref{Uv}}\label{sub:Uv}

For a state $Y=(\lambda,x,w,d,z)$, let
$\epsilon,\zeta_i,\delta_i\in\{1,-1\}$ be determined by
\[
 x\equiv\epsilon a(z)\pmod{2\Lambda},\qquad
 z_i\equiv\zeta_i a_{i-1}\pmod{2\Lambda},\qquad \cen{z_i}=\delta_i a_i,
\]
for $1\le i\le c$. They are unique since $1\le a_i\le\kappa<\Lambda$. Let $\eta=1$ if
either $w\ge0$ and $w\equiv0\pmod m$, or $w<0$ and $w\equiv2v\pmod m$. Otherwise, let
$\eta=-1$. The sign of $Y$ is defined by
\begin{equation}\label{sgn}
 \operatorname{sgn}(Y)=(-1)^d\,\epsilon\,\eta\prod_{i=1}^c(-\zeta_i\delta_i).
\end{equation}

\begin{lemma}\label{signL}
Both $J$ and $K$ reverse the sign of a state.
\end{lemma}

\begin{proof}
The map $J$ changes only the parity of $d$. The rule (K1) changes only $\epsilon$, and
the rule (K2) changes only $\eta$. In (K3)--(K5), we have $\eta=1$ both before and after
the move. The rule (K3) changes only $\epsilon$. For (K4), write $x=\rho u$ with
$\rho\in\{1,-1\}$, and let $\zeta$ and $\delta$ be the signs of the appended entry $u$.
Then $\epsilon$ changes from $\rho\zeta$ to $\rho\delta$, and the product
in~\eqref{sgn} gains the factor $-\zeta\delta$. Hence the sign is multiplied by $-1$.
The rule (K5) is the inverse of (K4).
\end{proof}

\begin{proof}[Proof of Proposition \ref{Uv}]
By Lemma~\ref{signL}, neither $J$ nor $K$ has a fixed point. The sign of the terminal
state in~\eqref{rankend} is $\epsilon=x/|\beta|$. Let $\lambda\in\PP(N)$ with
$j_\beta(\lambda)<v$. Starting with the terminal state in~\eqref{rankend} with $x=\beta$,
we apply $J,K,J,\ldots$ until $K$ is undefined. By Lemma~\ref{paths} and
Lemma~\ref{finite}, this procedure ends with a terminal state of the opposite sign,
that is, a terminal state with $x=-\beta$. Define $U_v(\lambda)$ to be the partition of
this terminal state. Starting with $x=-\beta$, we obtain the inverse map. This completes the proof.
\end{proof}

The list $z$ has a geometric interpretation. For each $z_i$, let $t_i$ be the integer nearest to
$z_i/(2\Lambda)$. There is no tie, since $|z_i-2\Lambda t_i|=a_{i-1}<\Lambda$. By the identity
\[
 4\Lambda t(z_i-\Lambda t)=z_i^2-(z_i-2\Lambda t)^2,
\]
among all rectangles of integer height $t$ and width $z_i-\Lambda t$, the maximal area is attained at
$t=t_i$. If $A$ denotes the sum of these maximal areas for $1\le i\le c$, then the sum in~\eqref{Ez}
telescopes, and we have $E(z)=4\Lambda(N-A)+a(z)^2$. In other words, the rule (K4) stores one rectangle
and the rule (K5) removes it, which explains the compensating change of $x^2$ in~\eqref{Y4zero}.

The construction does not extend to $m=11$, since the choice $\Lambda=\kappa+2=7$ would invalidate the
positivity of~\eqref{positive}. In fact, the partitions of $6$ show that the rank classes modulo $11$
are not equinumerous.

\section{Proof of Theorem \ref{rankth}}\label{cycles}

In this section, we prove Theorem~\ref{rankth}. We first express the domain and the range of
$U_v$ in terms of the rank classes. Since
$2^{-1}\equiv\kappa+1\pmod m$ and $\beta\equiv-4v\pmod m$, the condition $j_x(\lambda)=j$
is equivalent to $r(\lambda)\equiv(1-x)/2+j\pmod m$. Hence Proposition~\ref{Uv} gives a
bijection
\[
 U_v:\bigsqcup_{j=0}^{v-1}\A_{\kappa+1+2v+j}
 \longrightarrow\bigsqcup_{j=0}^{v-1}\A_{\kappa+1-2v+j}.
\]
Applying the cancellation procedure~\eqref{cancel} to $U_v$, we obtain a bijection
$\overline U_v$. The domains and the ranges of $U_v$ and $\overline U_v$ are listed in
Table~\ref{tab:Uv}, where $[i_1,\ldots,i_t]$ stands for
$\A_{i_1}\sqcup\cdots\sqcup\A_{i_t}$.

\begin{table}[ht]
\centering
\begin{tabular}{@{}ccrll@{}}\toprule
$m$&$v$&$\beta$&\multicolumn{1}{c}{$U_v$}&\multicolumn{1}{c}{$\overline U_v$}\\\midrule
5&1&1&$[0]\to[1]$&$[0]\to[1]$\\
5&2&2&$[2,3]\to[4,0]$&$[2,3]\to[4,0]$\\
7&1&3&$[6]\to[2]$&$[6]\to[2]$\\
7&2&$-1$&$[1,2]\to[0,1]$&$[2]\to[0]$\\
7&3&2&$[3,4,5]\to[5,6,0]$&$[3,4]\to[6,0]$\\\bottomrule
\end{tabular}
\caption{The bijections $U_v$ and $\overline U_v$.}\label{tab:Uv}
\end{table}

For $v=\kappa$, the bijection $\overline U_\kappa$ has range $\A_{-1}\sqcup\A_0$. This
explains the choice of $\beta$ in~\eqref{beta}. Define
\[
 \mathfrak B=\overline U_\kappa:\A_\kappa\sqcup\A_{-\kappa}
       \longrightarrow\A_{-1}\sqcup\A_0,
 \qquad
 \mathfrak D=\begin{cases}CU_1C,&\text{if }m=5,\\[2pt]
 U_1^{-1}\,\overline U_2^{\,-1},&\text{if }m=7.\end{cases}
\]
By Table~\ref{tab:Uv}, $\mathfrak D$ is a bijection from $\A_0$ to $\A_{-1}$.

\subsection{A bijection between two single classes}\label{sub:M}

We extract from $\mathfrak B$ and $\mathfrak D$ a bijection from $\A_0$ to
$\A_\kappa$. Consider the bipartite multigraph with black vertices $\lambda\in\A_0$ and
white vertices $\mu\in\A_\kappa$, whose edges are labeled by the elements of
$\A_\kappa\sqcup\A_{-\kappa}$. The two edges incident with each vertex are ordered as
follows:
\[
 \begin{array}{c|cc}
 &\text{first edge}&\text{second edge}\\\hline
 \text{white vertex }\mu&\mu&C\mu\\
 \text{black vertex }\lambda&\mathfrak B^{-1}(\lambda)&
                         \mathfrak B^{-1}(\mathfrak D\lambda)
 \end{array}
\]
It is clear that every label occurs exactly once at the white vertices and exactly once at the
black vertices. Hence each component of this graph is an even cycle, possibly consisting of a
pair of parallel edges. For a given direction around a component, we say that a vertex
is \emph{forward} if the cycle leaves it along its first edge, and \emph{backward}
otherwise. We choose a perfect matching on each component by distinguishing two cases.

\rulehead{Case (M1)} The numbers of forward vertices and backward vertices are
different. We choose the direction with more forward vertices. This direction is unique,
since the reversal of the direction interchanges the two numbers. Match each black
vertex with the next white vertex.

\rulehead{Case (M2)} The numbers of forward vertices and backward vertices are equal.
Assign an integer height to one edge. In walking around the cycle, increase the height by
one at every forward vertex and decrease it by one at every backward vertex. The total
change is zero, so the heights are well defined. At every vertex, the first edge is one
unit higher than the second edge. This property determines all heights up to a common
constant and does not depend on the direction of the walk. Select a highest edge and
every second edge after it. Between any two highest edges, the net change of the height
is zero, and so there is an even number of unit changes. Therefore, all highest edges
lead to the same matching, which covers every vertex exactly once.

\medskip
Combining (M1) and (M2), we obtain a bijection
\[
 \mathfrak M:\A_0\longrightarrow\A_\kappa.
\]

\subsection{Completion of the proof}

We are now in a position to prove Theorem~\ref{rankth}.

\begin{proof}[Proof of Theorem \ref{rankth}]
Define the maps $\psi_i$ on $\A_0$ for $0\le i\le\kappa$ by
\[
 \psi_0=\id,\qquad \psi_1=C\mathfrak DC,\qquad
 \psi_\kappa=\mathfrak M,\qquad
 \psi_2=\overline U_2^{\,-1}\ \text{ if }m=7,
\]
and let $\psi_{-i}=C\psi_iC$ for $1\le i\le\kappa$. Since conjugation maps $\A_i$ to
$\A_{-i}$, each $\psi_i$ is a bijection from $\A_0$ to $\A_i$, and
$C\psi_i=\psi_{-i}C$. For $\nu\in\A_0$, we arrange the partitions
\[
 \nu,\ \psi_1(\nu),\ \ldots,\ \psi_\kappa(\nu),\
 \psi_{-\kappa}(\nu),\ \ldots,\ \psi_{-1}(\nu)
\]
in a row. Every partition of $N$ occurs in exactly one position of exactly one row. Define $S$ to be the map which
sends each entry of a row to the next entry and the last entry to the first. In other words, for $i\in\Z/m\Z$,
\[
 S|_{\A_i}=\psi_{i+1}\psi_i^{-1}.
\]
It is clear that $S(\A_i)=\A_{i+1}$ and that every orbit of $S$ has length $m$. For
$\nu\in\A_0$ and every index $i$, we have
\[
 CSC\psi_i(\nu)=CS\psi_{-i}(C\nu)=C\psi_{1-i}(C\nu)=\psi_{i-1}(\nu)=S^{-1}\psi_i(\nu),
\]
which proves~\eqref{Srel}.

Let $W=CS$. By~\eqref{Srel}, we have $W^2=\id$, and
\[
 W\psi_i(\nu)=\psi_{-1-i}(C\nu).
\]
Thus $W$ maps $\A_i$ to $\A_{-1-i}$. If $\psi_i(\nu)$ is a fixed point of $W$, then
$2i\equiv-1\pmod m$, which gives $i=\kappa$, and $C\nu=\nu$. Since every self-conjugate
partition has rank zero, we deduce that
\begin{equation}\label{fixW}
 \operatorname{Fix}(W)=\mathfrak M(\operatorname{Fix}(C)).
\end{equation}
Hence $CS$ has as many fixed points as $C$. This completes the proof.
\end{proof}

\section{Examples of the rank cycles}\label{rankexamples}

In this section, we illustrate the constructions in Sections~\ref{intervals} and~\ref{cycles} by three examples.

\examplehead Let $m=7$ and $N=5$. In this case, $S$ consists of the single cycle
\[
 \underset{0}{(3,1^2)}\longrightarrow\underset{1}{(3,2)}\longrightarrow\underset{2}{(4,1)}
 \longrightarrow\underset{-4}{(1^5)}\longrightarrow\underset{4}{(5)}
 \longrightarrow\underset{-2}{(2,1^3)}\longrightarrow\underset{-1}{(2^2,1)}
 \longrightarrow\underset{0}{(3,1^2)},
\]
where the integers below the partitions are the ranks. Let $v=3$, so that $\kappa=3$, $\Lambda=5$ and
$\beta=2$. We compute $U_3((5))$. The rank of $(5)$ is four, and so $g((5),2)=9$, $j_2((5))=1$ and
$w^\circ((5),2)=7$. Each row of Table~\ref{tab:walk} lists a state $Y$ before the application of $J$ and its
threshold $s$. It also lists the two components changed by $J$ and the rule of $K$ leading to the next row.

\begin{table}[ht]
\centering

\begin{tabular}{@{}rcrrrcccrl@{}}\toprule
 &\multicolumn{5}{c}{$Y$}& &\multicolumn{2}{c}{$J(Y)$}&\\
\cmidrule(lr){2-6}\cmidrule(lr){8-9}
 & $\lambda$&$x$&$w$&$d$&$z$&$s$&$\mu$&$d^*$&$K$\\\midrule
1&$(5)$&2&7&0&$\emp$&3&$(1)$&1&(K1)\\
2&$(1)$&8&7&1&$\emp$&3&$(2)$&0&(K4)\\
3&$(2)$&1&0&0&$(8)$&0&$(1)$&1&(K1)\\
4&$(1)$&9&0&1&$(8)$&$-1$&$(1)$&2&(K1)\\
5&$(1)$&11&0&2&$(8)$&1&$\emp$&1&(K1)\\
6&$\emp$&$-1$&0&1&$(8)$&4&$(2)$&0&(K5)\\
7&$(2)$&$-8$&$-1$&0&$\emp$&4&$(3,1)$&$-1$&(K1)\\
8&$(3,1)$&$-2$&$-1$&$-1$&$\emp$&$-2$&$(2,1^3)$&0&terminal\\\bottomrule
\end{tabular}
\caption{The computation of $U_3((5))=(2,1^3)$ for $m=7$ and $N=5$.}\label{tab:walk}
\end{table}

In Row 5, a down move deletes the only column of $(1)$ and inserts a row of length zero, so that the empty
partition occurs in Row 6. The entry $8$ stored in Row 2 is removed in Row 6, where we use $-8\equiv-1\pmod7$.
Hence $U_3((5))=(2,1^3)$.

\examplehead Let $m=5$ and $N=9$. The six orbits of $S$ are the rows of
Table~\ref{tab:nine}, where the rightmost entry is mapped to the leftmost entry.

\begin{table}[ht]
\centering
\renewcommand{\arraystretch}{1.05}
\begin{tabular}{@{}ccccc@{}}\toprule
$\A_0$&$\A_1$&$\A_2$&$\A_3$&$\A_4$\\\midrule
$(7,2)$&$(3,1^6)$&$(2^4,1)$&$(9)$&$(2,1^7)$\\
$(5,1^4)$&$(2^3,1^3)$&$(3,2,1^4)$&$(6,2,1)$&$(6,3)$\\
$(4,3,1^2)$&$(5,2,1^2)$&$(5,2^2)$&$(4,1^5)$&$(3,2^3)$\\
$(4,2^2,1)$&$(4^2,1)$&$(6,1^3)$&$(3^2,1^3)$&$(4,2,1^3)$\\
$(3^3)$&$(4,3,2)$&$(5,3,1)$&$(3,2^2,1^2)$&$(3^2,2,1)$\\
$(2^2,1^5)$&$(8,1)$&$(1^9)$&$(5,4)$&$(7,1^2)$\\\bottomrule
\end{tabular}
\caption{The orbits of $S$ on the partitions of $9$.}\label{tab:nine}
\end{table}

In the first row, we have $\psi_1((7,2))=U_1((7,2))=(3,1^6)$ and
$\psi_{-1}((7,2))=CU_1C((7,2))=(2,1^7)$. Conjugation maps the first row to the last row in the reverse cyclic order.

\begin{figure}[!ht]
\centering
\begin{tikzpicture}[x=1cm,y=.76cm,>=Stealth,font=\small]
\draw[line width=1.9pt] (0,0)--(6,0) (0,-2.5)--(6,-2.5);
\draw (0,0)--(0,-2.5) (6,0)--(6,-2.5);
\draw[->,line width=.85pt] (.14,.15)--(1.15,.15);
\draw[->,line width=.85pt] (5.86,.15)--(4.85,.15);
\draw[->,line width=.85pt] (.15,-2.34)--(.15,-1.5);
\draw[->,line width=.85pt] (5.85,-2.34)--(5.85,-1.5);
\foreach \x/\y in {0/0,6/-2.5} \fill (\x,\y) circle(3.5pt);
\foreach \x/\y in {6/0,0/-2.5} \draw[fill=white] (\x,\y) circle(3.5pt);
\node[above left] at (0,0){$(4^2,2^2)$};
\node[above right] at (6,0){$(6,3^2)$};
\node[below left] at (0,-2.5){$(3,2^3,1^3)$};
\node[below right] at (6,-2.5){$(5,3,2,1^2)$};
\node[above] at (3,.1){$(6,3^2)$, height $2$};
\node[below] at (3,-2.55){$(7,4,1)$, height $0$};
\node[left] at (0,-1.25){$(3,2^3,1^3)$, height $1$};
\node[right] at (6,-1.25){$(3^3,1^3)$, height $1$};
\end{tikzpicture}
\caption{A component with equal numbers of forward and backward vertices.}
\label{fig:component}
\end{figure}
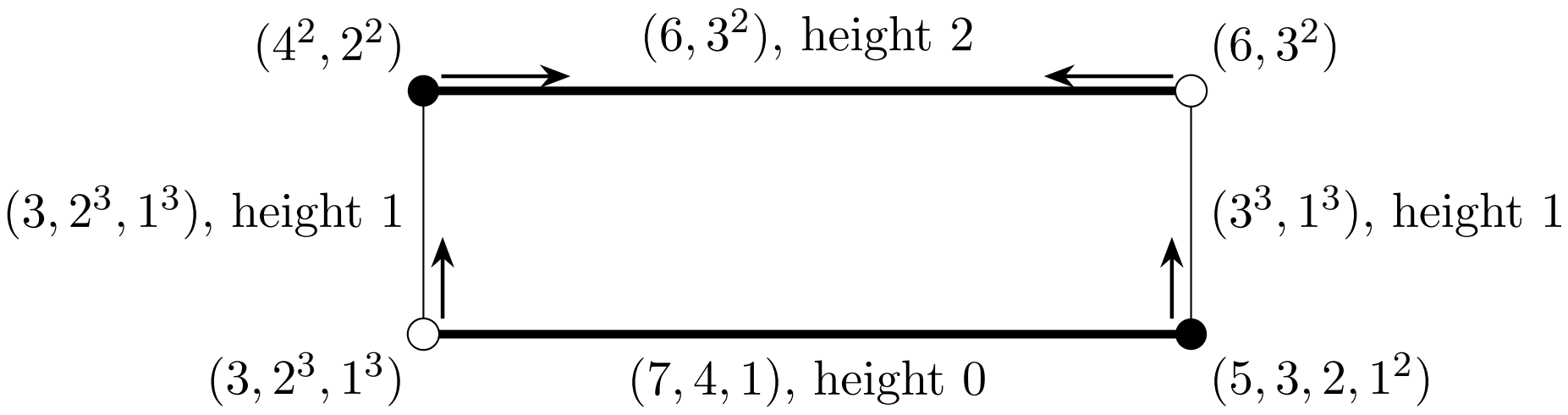

\examplehead Let $m=7$ and $N=12$. One component of the graph
in Subsection~\ref{sub:M} has four vertices, see Figure~\ref{fig:component}. The black
vertices belong to $\A_0$ and the white vertices belong to $\A_3$. Each arrow points from a
vertex along its first edge.

In either direction, there are two forward vertices, and so Case (M2) applies. The edge of
height two and the opposite edge of height zero are selected, which gives
\[
 \mathfrak M((4^2,2^2))=(6,3^2)\qquad\text{and}\qquad
 \mathfrak M((5,3,2,1^2))=(3,2^3,1^3).
\]
The orbit of $(4^2,2^2)$ is
\[
 \underset{0}{(4^2,2^2)}\to\underset{1}{(5,3,2^2)}\to\underset{2}{(6,2^3)}\to\underset{3}{(6,3^2)}
 \to\underset{-3}{(3^3,1^3)}\to\underset{-2}{(4^2,1^4)}\to\underset{-1}{(4^2,2,1^2)}\to\underset{0}{(4^2,2^2)}.
\]
The first partition is self-conjugate, and the fourth partition is fixed by $CS$, in agreement
with~\eqref{fixW}.

\section{Signed states for the crank}\label{states}

In this section, we introduce the signed states on which the involutions $R$ and $L$ act. Throughout
Sections~\ref{states}--\ref{crankexamples}, let $m=5$, $7$ or $11$. In contrast to the construction for the rank, every state has total weight $N$.

We reserve the colors $0,1,-1$ in $\Z/m\Z$ for direct transfers, and divide the
remaining colors into $a_m+1$ pairs $(c_i,-c_i)$ for $0\le i\le a_m$, where
$a_m=(m-5)/2$. These pairs are listed in Table~\ref{tab:colors}.

\begin{table}[ht]
\centering
\begin{tabular}{@{}ccll@{}}\toprule
$m$&$a_m$&$(c_0,\ldots,c_{a_m})$&Pairs $(c_i,-c_i)$\\\midrule
5&0&$(2)$&$(2,3)$\\
7&1&$(2,3)$&$(2,5),(3,4)$\\
11&3&$(2,5,7,3)$&$(2,9),(5,6),(7,4),(3,8)$\\\bottomrule
\end{tabular}
\caption{The pairs of opposite colors.}\label{tab:colors}
\end{table}

We consider the tuples
\[
 X=(e,D,P,M,H,A_0,\ldots,A_{m-1},f_1,\ldots,f_{a_m},b_1,\ldots,b_{a_m}),
\]
where $D,A_0,\ldots,A_{m-1}$ are partitions into distinct parts, $P,M,H$ are ordinary
partitions, the main mark $e$ and the auxiliary marks $f_i$ belong to $\{0,1\}$, and
the counters $b_i$ are nonnegative integers. For $m=5$, there are no auxiliary marks or
counters, and empty sums are zero. The subscripts of $A_j$ are read modulo $m$. Set
$\eta_0=e$ and $\eta_i=f_i$ for $1\le i\le a_m$, and let
\begin{equation}\label{hi}
 h_i=\ell(A_{c_i})-\ell(A_{-c_i})-\eta_i,\qquad
 B_c=\sum_{i=1}^{a_m}c_i b_i.
\end{equation}
The weight $w$, the color $\C\in\Z/m\Z$, the sign $\sigma$ and the statistic $G$ are
defined by
\begin{align*}
 w(X)&=|D|+|P|+|M|+m|H|+\sum_{j=0}^{m-1}|A_j|,\\
 \C(X)&\equiv\ell(P)-\ell(M)+\sum_{j=0}^{m-1}j\,\ell(A_j)-2e
 -\sum_{i=1}^{a_m}c_i(f_i+b_i)\pmod m,\\
 \sigma(X)&=(-1)^{\ell(D)+\sum_{j=0}^{m-1}\ell(A_j)+e+\sum_{i=1}^{a_m}f_i},\\
 G(X)&=\sum_{i=1}^{a_m}(h_i-b_i).
\end{align*}
Let $\X_N$ be the set of all $X$ with $w(X)=N$ and $|G(X)|\le N$. The elements of $\X_N$
are called \emph{signed states}. Since the sum of the auxiliary integers $h_i$ is at most
$N$, we have $\sum_i b_i\le2N$, and hence $\X_N$ is finite. For $m=7$, the second condition
reads $|h_1-b_1|\le N$, whereas for $m=11$ only the sum of the three differences is
bounded.

We now encode the partitions of $N$. Let $\lambda\in\PP(N)$, $e\in\{0,1\}$ and
$k=\omega(\lambda)$. Define $E_e(\lambda)$ to be the signed state with main mark $e$ in which
$D,H,A_0,\ldots,A_{m-1}$ are empty, all auxiliary marks and counters are zero, and $P,M$
are given as follows. If $k=0$, let
\begin{equation}\label{enc0}
 P=\lambda'\qquad\text{and}\qquad M=\emp.
\end{equation}
If $k>0$, write $\lambda=P\uplus B\uplus(1^k)$, where $P$ consists of the parts of $\lambda$
larger than $k$ and $B$ consists of the parts of $\lambda$ in the interval $[2,k]$. Regard
$B'$ as a sequence of length $k$ by adding zeros, and let
\begin{equation}\label{enc1}
 M=(B'_1+1,B'_2+1,\ldots,B'_k+1).
\end{equation}

In the first case, we have $|P|=N$ and $\ell(P)=\lambda_1$. In the second case, we have
$|M|=|B|+k$ and $\ell(M)=k$. Thus $E_e(\lambda)$ belongs to $\X_N$ with $G=0$, and by the
definition~\eqref{crank} of the crank, we find that
\begin{equation}\label{endpoint}
 \sigma(E_e(\lambda))=(-1)^e,\qquad
 \C(E_e(\lambda))\equiv\crk(\lambda)-2e\pmod m.
\end{equation}

We shall pair the encodings $E_0(\lambda)$ with the encodings
$E_1(\mu)$ of the same color. By~\eqref{endpoint}, the crank of $\mu$ is then congruent to
$\crk(\lambda)+2$ modulo $m$.

\section{Local moves}\label{tools}

In this section, we introduce three local moves, on which the constructions of $R$ and $L$ are based.

\subsection{Transfer of the least part}

Let $U$ be a partition into distinct parts and let $V$ be an ordinary partition. For a
specified set of allowed sizes, choose the least allowed size $u$ occurring in $U$ or
$V$. If $u$ is a part of $U$, then move it from $U$ to $V$, even if $V$ already contains
$u$. Otherwise, move one copy of $u$ from $V$ to $U$. Denote this operation by $\T$. All
positive sizes are allowed unless stated otherwise. The multiset union $U\uplus V$ is
preserved, and $u$ belongs to $U$ either before or after the move, but not both. Thus $\T$ is an
involution wherever it is defined, and it reverses the sign $(-1)^{\ell(U)}$.

For example, $\T$ maps the pair $((2),(5,2))$ to $(\emp,(5,2,2))$, since a part of $U$
takes priority over an equal part of $V$.

\subsection{Encoding a pair of opposite colors}

For an integer $h$, let $T(h)=h(h+1)/2$.

\begin{lemma}\label{code}
There is a bijection between the triples $(U,V,\eta)$, where $U$ and $V$ are partitions
into distinct parts and $\eta\in\{0,1\}$, and the pairs $(\tau,h)$, where $\tau$ is a
partition and $h$ is an integer. Under this bijection,
\begin{align}
 h&=\ell(U)-\ell(V)-\eta,\label{code1}\\
 |U|+|V|&=|\tau|+T(h),\label{code2}\\
 \ell(U)+\ell(V)+\eta&\equiv h\pmod2.\label{code3}
\end{align}
\end{lemma}

\begin{proof}
Consider the sequence $0,-1,-2,\ldots$. Remove $-v$ for each part $v$ of $V$, remove $0$ if
$\eta=1$, and insert the parts of $U$. List the resulting integers as $z_1>z_2>\cdots$, and
define
\[
 \tau_r=z_r-h+r-1,\qquad r\ge1,
\]
where $h$ is given by~\eqref{code1}. Let $c=1+\max(V\cup\{0\})$ and $k=c+1+h$. Then exactly $k$ of
the integers $z_r$ are at least $-c$, and $z_k=-c$ is followed by consecutive integers. Thus
$\tau_r=0$ for $r\ge k$, and $\tau_r-\tau_{r+1}=z_r-z_{r+1}-1\ge0$. Hence $\tau$ is a
partition. Moreover,
\begin{align*}
 |\tau|&=\sum_{r=1}^{k}z_r-\sum_{a=-c}^{h}a\\
 &=|U|+|V|-T(c)-\bigl(T(h)-T(c)\bigr)\\
 &=|U|+|V|-T(h),
\end{align*}
which proves~\eqref{code2}. The relation~\eqref{code3} follows from~\eqref{code1}.

Conversely, given $(\tau,h)$, we add zeros to $\tau$ and form $z_r=\tau_r+h+1-r$ for
$r\ge1$. The positive entries constitute $U$, the negatives of the missing negative integers
constitute $V$, and $\eta=1$ if and only if $0$ is missing. For $c\ge\max(1,\ell(\tau)-h)$,
the entry $-c$ is in position $c+1+h$. Counting the entries up to this position, we recover
$\ell(U)-\ell(V)-\eta=h$. So the two constructions are inverse to each other. This completes the proof.
\end{proof}

For example, let $(U,V,\eta)=(\emp,(1),1)$. The sequence begins with $-2$, and so
$(\tau,h)=(\emp,-2)$. If $\tau$ is changed to $(1)$ and $h$ is fixed, then the new sequence is
$-1,-3,-4,\ldots$. The missing nonpositive integers are $0$ and $-2$, which gives
$(\emp,(2),1)$. This type of decoding occurs in Rule~(S1) below.

\subsection{Franklin's involution}

We recall the involution of Franklin~\cite{Franklin}. Let $F$ be a nonempty partition into
distinct parts. Let $s$ be the least part of $F$, and let $t$ be the length of the longest
initial run of consecutive parts starting with the largest part. We say that $F$ is
\emph{exceptional} if $F=\emp$, or $t=\ell(F)$ and $s\in\{t,t+1\}$. The nonempty exceptional
partitions are precisely $(2a-1,2a-2,\ldots,a)$ and $(2a,2a-1,\ldots,a+1)$ for $a\ge1$.

Assume that $F$ is not exceptional. If $s\le t$, then delete the part $s$ and add one to each
of the first $s$ parts. At least $s$ parts remain, since otherwise $s=t=\ell(F)$. In the
resulting partition, the initial run has length $s$ and the least part exceeds $s$. Moreover, if
exactly $s$ parts remain, then the least part is at least $s+2$. If $s>t$, then subtract one
from each of the first $t$ parts and add a new part $t$. If the initial run is not the whole
partition, then the gap after the run is at least two, and if it is the whole partition, then
$s\ge t+2$. Hence all parts remain distinct, the new least part is $t$, and the new initial run
has length at least $t$. These two operations are inverse to each other, preserve the size and
change the number of parts by one. We denote the resulting partial involution by $\F$.

\section{The involution \texorpdfstring{$R$}{R}}\label{right}

In this section, we construct the involution $R$.

\begin{prop}\label{Rprop}
There is an involution $R$ on $\X_N$ without fixed points which preserves $w$, $\C$ and $G$ and
reverses $\sigma$.
\end{prop}

The involution $R$ is defined by a list of rules. For a given signed state, we apply the first
applicable rule exactly once. The components which are not mentioned stay fixed. In particular,
$H$ and all counters $b_i$ are fixed by $R$.

\subsection{Rules (R1)--(R3)}

\rulehead{Rules (R1) and (R2)} Apply $\T$ to $(A_1,P)$ if possible. Otherwise, apply $\T$ to
$(A_{m-1},M)$ if possible. When a part is moved from $A_1$ to $P$, the color changes by $1-1=0$,
and when a part is moved from $A_{m-1}$ to $M$, the color changes by $-1-(m-1)=-m\equiv0$. Both
rules preserve the weight and $G$ and reverse the sign. After the move, the same rule is again
the first applicable rule, and it performs the reverse move.

\rulehead{Rule (R3)} Suppose that (R1) and (R2) do not apply. Then we have
$A_1=P=A_{m-1}=M=\emp$. For $m=5$, if $D$ is not exceptional, then apply $\F$ to $D$. This
preserves the weight and the color and reverses the sign. So we may assume in what follows that
$D$ is exceptional when $m=5$.

\medskip
In the remaining cases, we use Lemma~\ref{code} to encode each triple
$(A_{c_i},A_{-c_i},\eta_i)$ as a pair $(\tau_i,h_i)$ for $0\le i\le a_m$, where $h_i$ agrees
with~\eqref{hi}. By~\eqref{code1}--\eqref{code3}, we have
\begin{align}
 N&=m|H|+|A_0|+|D|+\sum_{i=0}^{a_m}\bigl(|\tau_i|+T(h_i)\bigr),\label{rweight}\\
 \C+B_c&\equiv\sum_{i=0}^{a_m}c_i h_i\pmod m,\label{rcolor}\\
 \sigma&=(-1)^{\ell(A_0)+\ell(D)+\sum_{i=0}^{a_m}h_i}.\label{rsign}
\end{align}
After one of the operations described below, we decode all pairs $(\tau_i,h_i)$ by
Lemma~\ref{code}. In this step all marks are restored, even when the corresponding $h_i$ is
fixed.

\subsection{Rules (S1) and (S2) and the last case for \texorpdfstring{$m=5,7$}{m=5,7}}

\rulehead{Rules (S1) and (S2)} Apply $\T$ to $(A_0,\tau_0)$ if possible. If this is not possible
and $m=7$ or $11$, then apply $\T$ to $(D,\tau_1)$ if possible. All $h_i$ are fixed. It follows
from~\eqref{rweight}--\eqref{rsign} that the weight and the color are preserved and the sign is
reversed. After the move, the same pair is selected and the earlier rules still do not apply. In
particular, (S1) leaves $D$ fixed.

\rulehead{The last case for $m=5$} Suppose that $A_0=\tau_0=\emp$ and $D$ is exceptional. Then
$|D|$ is either zero or of the form $t(3t\pm1)/2$, and hence $|D|$ is congruent to $0$, $1$ or $2$
modulo $5$. A triangular number is congruent to $0$, $1$ or $3$ modulo $5$. Since $N\equiv4\pmod5$,
the relation~\eqref{rweight} forces $|D|\equiv1$ and $T(h_0)\equiv3\pmod5$, which implies that
$h_0\equiv2\pmod5$. Replace $h_0$ by
\begin{equation}\label{refl}
 h_0^*=-1-h_0.
\end{equation}

\rulehead{The last case for $m=7$} Suppose that $A_0=\tau_0=D=\tau_1=\emp$. By~\eqref{rweight}, we
have
\[
 (2h_0+1)^2+(2h_1+1)^2=56(n-|H|)+42\equiv0\pmod7 .
\]
Since $-1$ is not a square modulo $7$, we deduce that $h_0\equiv h_1\equiv3\pmod7$. Replace $h_0$
by $h_0^*=-1-h_0$ and keep $h_1$ fixed.

\medskip
In both cases, the reflection~\eqref{refl} preserves $T(h_0)$ and $G$. The difference
$h_0^*-h_0=-1-2h_0$ is odd and divisible by $m$. By~\eqref{rcolor} and~\eqref{rsign}, the color is
preserved and the sign is reversed. Applying the same reflection again, we recover the original
state. This completes the definition of $R$ for $m=5$ and $m=7$.

\subsection{A change of coordinates for \texorpdfstring{$m=11$}{m=11}}

From now on to the end of this section, let $m=11$. The four encodings are given by
\[
\begin{aligned}
 (A_2,A_9,e)&\longleftrightarrow(\tau_0,h_0),&\qquad
 (A_5,A_6,f_1)&\longleftrightarrow(\tau_1,h_1),\\
 (A_7,A_4,f_2)&\longleftrightarrow(\tau_2,h_2),&
 (A_3,A_8,f_3)&\longleftrightarrow(\tau_3,h_3).
\end{aligned}
\]
In the remaining cases, we have $A_0=\tau_0=D=\tau_1=\emp$. Let $x_i=2h_i+1$ for $0\le i\le3$,
and write $x=(x_0,\ldots,x_3)^{\mathsf T}$ and $y=(y_0,\ldots,y_3)^{\mathsf T}$. Set
\begin{equation}\label{Q}
 Q=\begin{pmatrix}
 1&0&1&-1\\ 0&1&1&1\\ -1&-1&1&0\\ -1&1&0&-1
 \end{pmatrix},\qquad y=Qx.
\end{equation}
We have $Q^{\mathsf T}Q=3I_4$, so that $x=\frac13Q^{\mathsf T}y$. Since the $x_i$
are odd, every $y_i$ is odd. Let $Q_i$ denote the $i$-th row of $Q$, where $0\le i\le3$. Then
$rQ_0+sQ_1=(r,s,r+s,s-r)$. Setting $(r,s)=(2,5)$, we obtain $(2,5,7,3)$, which explains the order
of the colors in Table~\ref{tab:colors}. Hence $2y_0+5y_1=\sum_{i=0}^3c_ix_i$. Using
$x_i^2=8T(h_i)+1$, $\sum_{i=0}^3c_i=17$ and $y_1=x_1+x_2+x_3$, we find that
\begin{align}
 24N+12&=264|H|+24(|\tau_2|+|\tau_3|)+\sum_{i=0}^3 y_i^2,\label{norm}\\
 2(\C+B_c)&\equiv2y_0+5y_1-17\pmod{11},\label{yc}\\
 G&=\frac{y_1-3}2-b_1-b_2-b_3.\label{yg}
\end{align}

We shall change a single coordinate $y_j$ with $j\in\{2,3\}$. Observe that the sum of the entries
of $Q_2$ and the sum of the entries of $Q_3$ are both equal to $-1$. If only $y_j$ is changed, and
$y_j^*=y_j+6d$ for some $d\in\Z$, then the inverse matrix gives
\begin{equation}\label{increment}
 x_i^*=x_i+2dQ_{ji},\qquad h_i^*=h_i+dQ_{ji},\qquad
 \sum_{i=0}^3(h_i^*-h_i)=-d.
\end{equation}
In particular, the new $h_i$ are integers. By~\eqref{yc} and~\eqref{yg}, the color and $G$ are
preserved, and by~\eqref{rsign}, the sign is multiplied by $(-1)^d$. Therefore, it remains to
preserve~\eqref{norm} and to ensure that $d$ is odd.

\subsection{Rules (S3)--(S5) for \texorpdfstring{$m=11$}{m=11}}

\rulehead{Rule (S3)} If $3\mid y_j$ for some $j\in\{2,3\}$, then choose the smallest such $j$, and
replace $y_j$ by $-y_j$. All $\tau_i$ are fixed. The sum of squares in~\eqref{norm} is preserved,
and we have $d=-y_j/3$, which is odd since $y_j$ is odd. The divisibility of $y_2$ and $y_3$ by $3$
is unchanged. Hence the same reflection recovers the original state.

\rulehead{Rule (S4)} Suppose that neither $y_2$ nor $y_3$ is divisible by $3$. For $j=2,3$, there
are unique integers $k_j$ and $\varepsilon_j$ such that
\[
 y_j=6k_j+\varepsilon_j,\qquad k_j\in\Z,\qquad \varepsilon_j\in\{1,-1\}.
\]
Choose the smallest $j\in\{2,3\}$ with $(k_j,\tau_j)\ne(0,\emp)$. If there is no such $j$, then
proceed to (S5). Otherwise, write $(k,\varepsilon,\tau)=(k_j,\varepsilon_j,\tau_j)$. For $a=|k|$,
define
\[
 F_\varepsilon(k)=
 \begin{cases}
 \emp,&\text{if }k=0,\\
 (2a,2a-1,\ldots,a+1),&\text{if }\varepsilon k>0,\\
 (2a-1,2a-2,\ldots,a),&\text{if }\varepsilon k<0.
 \end{cases}
\]
For fixed $\varepsilon$, these are exactly the exceptional partitions for Franklin's involution, and
each exceptional partition occurs for exactly one integer $k$. Furthermore,
\begin{equation}\label{pent}
 |F_\varepsilon(k)|=\frac{k(3k+\varepsilon)}2=\frac{y_j^2-1}{24},
 \qquad \ell(F_\varepsilon(k))=|k|\equiv k\pmod2.
\end{equation}

Let $W=|F_\varepsilon(k)|+|\tau|$, which is positive. Consider the finite set of all pairs $(F,\rho)$
with $|F|+|\rho|=W$, where $F$ is a partition into distinct parts and $\rho$ is an ordinary partition.
On this set, $\T$ is defined everywhere since $W>0$, whereas $\F$ acts on the first component and is
undefined if and only if $F$ is exceptional. Starting with $(F_\varepsilon(k),\tau)$, we apply
$\T,\F,\T,\ldots$ until $\F$ is undefined. By Lemma~\ref{paths}, this procedure pairs
$(F_\varepsilon(k),\tau)$ with another pair of the form $(F_\varepsilon(k^*),\tau^*)$, and the number of
steps is odd. Each step changes the parity of $\ell(F)$. Hence, by~\eqref{pent}, $d=k^*-k$ is odd.
Replace $y_j$ and $\tau_j$ by
\[
 y_j^*=6k^*+\varepsilon\qquad\text{and}\qquad\tau_j^*=\tau^*,
\]
and keep all other $y_i$ and $\tau_i$ fixed. Since
\[
 (y_j^*)^2+24|\tau_j^*|=24W+1=y_j^2+24|\tau_j|,
\]
the weight is preserved. By~\eqref{increment}, the new coordinates are integers and the sign is
reversed. The residue $\varepsilon$ is unchanged, $W$ is still positive, and a smaller index which was
not chosen is still not chosen. Hence the same $j$ is chosen for the new state, and by
Lemma~\ref{paths} we recover the original state.

For example, let $\varepsilon=1$, $k=0$ and $\tau=(3)$. Then the above procedure gives
\[
 (\emp,(3))\xrightarrow{\ \T\ }((3),\emp)
 \xrightarrow{\ \F\ }((2,1),\emp)\xrightarrow{\ \T\ }((2),(1)).
\]
Thus $k^*=1$. The coordinate $y_j$ increases from $1$ to $7$ and the size of $\tau_j$ decreases from
$3$ to $1$.

\rulehead{Rule (S5)} In the remaining case, all four partitions $\tau_i$ are empty and
$y_2^2=y_3^2=1$. This is the only case for $m=11$ in which the hypothesis $N=11n+6$ is used.
By~\eqref{norm}, we have
\[
 y_0^2+y_1^2=24N+10-264|H|=264(n-|H|)+154\equiv0\pmod{11}.
\]
Since $-1$ is not a square modulo $11$, we deduce that $11\mid y_0$ and $11\mid y_1$. Define the new
state by
\begin{equation}\label{last}
 (h_0,h_1,h_2,h_3)\longmapsto(-1-h_0,h_1,h_3,h_2).
\end{equation}
The weight is preserved since $T(-1-h_0)=T(h_0)$. The sum of the $h_i$ changes by the odd integer
$-1-2h_0$, and so the sign is reversed. By~\eqref{Q}, the corresponding change of $y$ is given by
\[
 (y_0,y_1,y_2,y_3)\longmapsto(-y_0,y_1,-y_3,-y_2).
\]
Thus $G$ is preserved by~\eqref{yg}, and~\eqref{yc} shows that twice the change of the color is
congruent to $-4y_0\equiv0\pmod{11}$. Hence the color is preserved. The conditions of (S5) are
preserved, and~\eqref{last} is its own inverse.

\begin{proof}[Proof of Proposition \ref{Rprop}]
We have shown that each rule preserves $w$, $\C$ and $G$ and reverses $\sigma$. In particular, $R$
maps $\X_N$ to itself. After the application of a rule, the earlier rules remain inapplicable. By
Lemma~\ref{code}, each triple $(A_{c_i},A_{-c_i},\eta_i)$, including the mark, is uniquely
determined by the updated pair $(\tau_i^*,h_i^*)$. Hence $R^2=\id$. Since $R$ reverses the sign, it
has no fixed points.
\end{proof}

\section{The partial involution \texorpdfstring{$L$}{L}}\label{left}

In this section, we construct the partial involution $L$.

\begin{prop}\label{Lprop}
There is a sign-reversing partial involution $L$ on $\X_N$ which preserves $w$ and $\C$. The signed
states outside the domain of $L$ are exactly the encodings $E_e(\lambda)$ for $\lambda\in\PP(N)$ and
$e\in\{0,1\}$.
\end{prop}

As in the previous section, $L$ is defined by a list of rules, and we apply the first applicable rule
exactly once. The conditions under which $L$ is undefined are specified in (L2) and (L4).

\subsection{Rules (L0)--(L2)}

\rulehead{Rule (L0)} Let $s_i=f_i+b_i$ for $1\le i\le a_m$. If $s_i>0$ for some $i$, then choose the
least such $i$ and interchange
\[
 (f_i,b_i)=(0,s_i)\qquad\text{and}\qquad(f_i,b_i)=(1,s_i-1).
\]
This changes one binary mark and preserves all $s_i$. Hence the same index is chosen for the new
state, the weight and the color are preserved, and the sign is reversed. Moreover,
\[
 G=\sum_{i=1}^{a_m}\bigl(\ell(A_{c_i})-\ell(A_{-c_i})-s_i\bigr)
\]
is preserved.

\medskip
In all subsequent rules, the integers $f_i$ and $b_i$ are zero and remain zero. Consequently, both
before and after the application of any of these rules, we have
\[
 |G|\le\sum_{i=1}^{a_m}\bigl(\ell(A_{c_i})+\ell(A_{-c_i})\bigr)
 \le\sum_{j=0}^{m-1}|A_j|\le N.
\]
Hence the subsequent rules may change $G$, but the resulting states still belong to $\X_N$.

\rulehead{Rule (L1)} Suppose that at least one of the partitions $H,A_0,\ldots,A_{m-1}$ is nonempty.
Let $u$ be the least part occurring in these partitions. Let $\Gamma=\{j:u\in A_j\}$ and $a=\#\Gamma$.
\begin{itemize}
\item[(a)] If $a=0$, then remove one part $u$ from $H$ and insert $u$ into every $A_j$.
\item[(b)] If $a=m$, then remove $u$ from every $A_j$ and insert one part $u$ into $H$.
\item[(c)] If $1\le a<m$, then let $t\in\Z/m\Z$ be the unique solution of
\begin{equation}\label{shift}
 at\equiv2(1-2e)\pmod m.
\end{equation}
Remove $u$ from $A_j$ for all $j\in\Gamma$, and then insert $u$ into $A_j$ for all $j\in\Gamma+t$. Replace
$e$ by $e^*=1-e$, and keep $H$ fixed.
\end{itemize}
The cases (a) and (b) are inverse to each other. They preserve the weight, change the color by
$\pm m(m-1)/2\equiv0\pmod m$, and change the total number of parts of the $A_j$ by the odd number $m$.
In the case (c), the part $u$ is removed from all $A_j$ before it is inserted, so that an overlap of
$\Gamma$ and $\Gamma+t$ causes no difficulty. The weight and the total number of parts of the $A_j$ are
preserved, the change of $e$ reverses the sign, and the change of the color is
$at-2(e^*-e)\equiv0\pmod m$. For the new state, the same $u$ and the same $a$ are obtained,
and~\eqref{shift} gives $-t$. Hence the original state is recovered.

\rulehead{Rule (L2)} From now on, we have $H=A_0=\cdots=A_{m-1}=\emp$. Let
\[
 \delta=\begin{cases}1,&\text{if }1\in D,\\0,&\text{otherwise},\end{cases}
 \qquad k=\ell(M)+\ell(D)-\delta.
\]
Suppose that $k=0$. Then $M=\emp$ and $D$ is either $\emp$ or $(1)$. Apply $\T$ to $(D,P')$, where only
the size $1$ is allowed, and then conjugate the second partition. If neither $D$ nor $P'$ contains the
part $1$, then $L$ is undefined. Otherwise, $\ell(P)$ is preserved, since $|P'|=N-\delta\ge3$ and the
transfer of a part of size one does not change the largest part of $P'$. Hence this rule preserves the
weight and the color. It changes $\delta$ and keeps $k=0$.

\subsection{Rules (L3) and (L4)}

Suppose now that $k>0$. We first rewrite the pair $(D,M)$. We merge the parts of $D$ greater than one with
all parts of $M$ into a weakly decreasing sequence $v_1\ge v_2\ge\cdots\ge v_k$. Here a part of $D$
is placed after the equal parts of $M$. Let $I\subseteq\{1,2,\ldots,k\}$ be the set of positions
occupied by the parts of $D$. Define
\[
 u_r=\#\{j\in I:j\ge r\},\qquad
 q_r=v_r-1-u_r,\qquad B=(q_1,q_2,\ldots,q_k)',
\]
for $1\le r\le k$. By the convention on equal parts, we have
\[
 q_r-q_{r+1}=v_r-v_{r+1}-\chi(r\in I)\ge0,
\]
where $\chi(r\in I)=1$ if $r\in I$ and $\chi(r\in I)=0$ otherwise. If $k\in I$, then $v_k\ge2$. So in
all cases $q_k\ge0$. Thus $B$ is a partition, where zeros are discarded before the conjugation, and all
parts of $B$ are at most $k$.

Conversely, given $\delta$, $k$, $I$ and $B$, we regard $B'$ as a sequence of length $k$ by adding zeros
and set
\begin{equation}\label{recon}
 v_r=B'_r+1+\#\{j\in I:j\ge r\},\qquad 1\le r\le k.
\end{equation}
The entries $v_r$ with $r\in I$ constitute the parts of $D$ greater than one, the other entries
constitute $M$, and $D$ has an additional part $1$ if $\delta=1$. Each entry $v_r$ with $r\in I$ is at
least two and exceeds the next entry if there is one. Hence we recover the distinct parts of $D$ and the
convention on equal parts. Since each $j\in I$ contributes one to each of the first $j$ entries, we have
\begin{equation}\label{account}
 |D|+|M|=\delta+k+|B|+\sum_{j\in I}j,\qquad
 \ell(D)=\delta+\#I,\qquad \ell(M)=k-\#I.
\end{equation}

\rulehead{Rule (L3)} Regard $I$ as a partition into distinct parts. Apply $\T$ to $(I,P)$ with the allowed
sizes $1,2,\ldots,k$ if possible, keep $\delta$, $k$ and $B$ fixed, and reconstruct $D$ and $M$
by~\eqref{recon}. When $r$ is moved from $I$ to $P$, by~\eqref{account} the size $|P|$ increases by $r$
and $|D|+|M|$ decreases by $r$. Both $\ell(P)$ and $\ell(M)$ increase by one, and so the color is
preserved. The length of $D$ decreases by one, and so the sign is reversed. The reverse move has the
opposite effects, and the same size is selected for the new state.

\rulehead{Rule (L4)} Suppose that (L3) does not apply. Then $I=\emp$ and all parts of $P$ exceed $k$.
Apply $\T$ to $((1^\delta),B)$, where only the size $1$ is allowed, and keep $k$, $I$ and $P$ fixed. If
$\delta=0$ and $1\notin B$, then $L$ is undefined. Otherwise, reconstruct $D$ and $M$ by~\eqref{recon}.
Both $\delta+|B|$ and $\ell(M)$ are preserved, whereas $\delta$ changes. Thus the weight and the color are
preserved and the sign is reversed. The rule (L3) remains inapplicable, and the reverse move recovers the
original state.

\medskip
As an example of (L3), let $D=M=(3)$ and $P=\emp$. By the convention on equal parts, the part of $D$ is in
the second position. So $k=2$, $I=\{2\}$ and $(q_1,q_2)=(1,1)$, which gives $B=(2)$. Moving $2$ from $I$ to
$P$, we obtain $I^*=\emp$ and $P^*=(2)$, and the reconstruction yields $D^*=\emp$ and $M^*=(2,2)$. Both
$\ell(P)$ and $\ell(M)$ have increased by one. 

\begin{proof}[Proof of Proposition \ref{Lprop}]
We have shown that each rule is involutive on its domain, preserves $w$ and $\C$ and reverses $\sigma$. It
remains to determine the states on which $L$ is undefined. For such a state, (L0) and (L1) do not apply. If
$k=0$, then (L2) is undefined if and only if $D=M=\emp$ and $1\notin P'$. In this case, let $\lambda=P'$. If
$k>0$, then (L3) and (L4) do not apply if and only if $D=\emp$, $k=\ell(M)$, all parts of $P$ exceed $k$, and
$1\notin B$. In this case, let
\[
 B=(M_1-1,M_2-1,\ldots,M_k-1)'\qquad\text{and}\qquad
 \lambda=P\uplus B\uplus(1^k).
\]
All parts of $B$ lie in the interval $[2,k]$. These formulas are inverse to the encodings~\eqref{enc0}
and~\eqref{enc1}. Conversely, $L$ is undefined on both types of encodings. This completes the proof.
\end{proof}

\section{Proof of Theorem \ref{main}}\label{finish}

In this section, we prove Theorem~\ref{main} by applying the involution principle to $R$ and $L$.

\begin{proof}[Proof of Theorem \ref{main}]
Let $\lambda\in\B_i$ and let $X_0=E_0(\lambda)$. By Proposition~\ref{Rprop} and
Proposition~\ref{Lprop}, we may apply Lemma~\ref{paths} to $U=R$ and $V=L$ on the finite set $\X_N$. We
obtain a path
\begin{equation}\label{crankpath}
 X_0\xrightarrow{\ R\ }X_1\xrightarrow{\ L\ }X_2
 \xrightarrow{\ R\ }\cdots\xrightarrow{\ L\ }X_{2s}\xrightarrow{\ R\ }X_{2s+1},
\end{equation}
where $s\ge0$ and $X_{2s+1}$ is again an encoding. Since each step reverses the sign, the sign of
$X_{2s+1}$ is negative. By~\eqref{endpoint}, there is a unique partition $\mu\in\PP(N)$ such that
$X_{2s+1}=E_1(\mu)$. Define $\Phi_i(\lambda)=\mu$. Since the color is preserved, we have
\[
 i\equiv\crk(\lambda)\equiv\C(X_0)
 \equiv\C(X_{2s+1})\equiv\crk(\mu)-2\pmod m,
\]
and hence $\mu\in\B_{i+2}$. Conversely, for $\mu\in\B_{i+2}$, we start with $E_1(\mu)$ and apply $R$ first.
Then the path~\eqref{crankpath} is traversed in the reverse direction, and we arrive at an encoding
$E_0(\lambda)$ with $\lambda\in\B_i$. This gives the inverse of $\Phi_i$. Hence $\Phi_i$ is a bijection.

Let $F$ be the permutation of $\PP(N)$ whose restriction to $\B_i$ is $\Phi_i$ for each $i\in\Z/m\Z$. Since
$2$ is a unit modulo $m$, the length of each orbit of $F$ is a multiple of $m$, but it need not be equal to
$m$. We therefore define $T_c$ by
\begin{equation}\label{close}
 T_c(\lambda)=
 \begin{cases}
 F(\lambda),&\text{if }\lambda\notin\B_{-2},\\
 F^{-(m-1)}(\lambda),&\text{if }\lambda\in\B_{-2}.
 \end{cases}
\end{equation}
For $\nu\in\B_0$, consider the row
\[
 \nu,\ F(\nu),\ F^2(\nu),\ \ldots,\ F^{m-1}(\nu).
\]
It contains exactly one partition from each class $\B_i$. For fixed $r$, the map $F^r$ is a bijection from
$\B_0$ to $\B_{2r}$, and so these rows partition $\PP(N)$. The last entry of each row belongs to
$\B_{2(m-1)}=\B_{-2}$. By~\eqref{close}, the permutation $T_c$ maps each entry of a row to the next entry and
maps the last entry to the first. Hence $T_c(\B_i)=\B_{i+2}$ and every orbit of $T_c$ has length $m$. This completes the proof.
\end{proof}

\section{Examples of the crank cycles}\label{crankexamples}

In this section, we illustrate the paths~\eqref{crankpath} by three examples. Recall that a cycle of $T_c$ for
$m=5$ is given after Theorem~\ref{main}. In the
tables below, $a:\rho$ means that $A_a=\rho$, and empty partitions $A_a$ are omitted.

\examplehead Let $m=7$, $N=5$ and $\lambda=(2,2,1)$, so that $\crk(\lambda)=1$. The encoding
$E_0(\lambda)$ has $e=0$, $P=(2,2)$ and $M=(1)$. The path~\eqref{crankpath} is given in
Table~\ref{tab:nineteen}. Throughout the path, we have $f_1=b_1=0$, $D=H=\emp$, $w=5$ and $\C=1$, and the sign
at step $j$ is $(-1)^j$. The column $(u,t)$ lists the size $u$ of the part which is moved and, for (L1)(c), the
shift $t$ determined by~\eqref{shift}.

\begin{table}[ht]
\centering\small

\begin{tabular}{@{}rlcccll@{}}\toprule
$j$&Rule&$(u,t)$&$e$&$P$&$M$&Colored parts\\\midrule
0&&&0&$(2,2)$&$(1)$&\\
1&(R1)&$(2,-)$&0&$(2)$&$(1)$&$1:(2)$\\
2&(L1)(c)&$(2,2)$&1&$(2)$&$(1)$&$3:(2)$\\
3&(R1)&$(2,-)$&1&$\emp$&$(1)$&$1:(2),\ 3:(2)$\\
4&(L1)(c)&$(2,6)$&0&$\emp$&$(1)$&$0:(2),\ 2:(2)$\\
5&(R2)&$(1,-)$&0&$\emp$&$\emp$&$0:(2),\ 2:(2),\ 6:(1)$\\
6&(L1)(c)&$(1,2)$&1&$\emp$&$\emp$&$0:(2),\ 1:(1),\ 2:(2)$\\
7&(R1)&$(1,-)$&1&$(1)$&$\emp$&$0:(2),\ 2:(2)$\\
8&(L1)(c)&$(2,6)$&0&$(1)$&$\emp$&$1:(2),\ 6:(2)$\\
9&(R1)&$(1,-)$&0&$\emp$&$\emp$&$1:(2,1),\ 6:(2)$\\
10&(L1)(c)&$(1,2)$&1&$\emp$&$\emp$&$1:(2),\ 3:(1),\ 6:(2)$\\
11&(R1)&$(2,-)$&1&$(2)$&$\emp$&$3:(1),\ 6:(2)$\\
12&(L1)(c)&$(1,5)$&0&$(2)$&$\emp$&$1:(1),\ 6:(2)$\\
13&(R1)&$(1,-)$&0&$(2,1)$&$\emp$&$6:(2)$\\
14&(L1)(c)&$(2,2)$&1&$(2,1)$&$\emp$&$1:(2)$\\
15&(R1)&$(1,-)$&1&$(2)$&$\emp$&$1:(2,1)$\\
16&(L1)(c)&$(1,5)$&0&$(2)$&$\emp$&$1:(2),\ 6:(1)$\\
17&(R1)&$(2,-)$&0&$(2,2)$&$\emp$&$6:(1)$\\
18&(L1)(c)&$(1,2)$&1&$(2,2)$&$\emp$&$1:(1)$\\
19&(R1)&$(1,-)$&1&$(2,2,1)$&$\emp$&\\\bottomrule
\end{tabular}
\caption{The path from $E_0((2,2,1))$ to $E_1((3,2))$ for $m=7$.}\label{tab:nineteen}
\end{table}

At step $4$, the colors $\{1,3\}$ are shifted by $6$ to $\{0,2\}$, and only then can (R2) move the part $1$
from $M$ to $A_6$. At step $8$, the part $1$ of $P$ is not taken into account in (L1). Finally, the
partition $P'=(3,2)$ at step $19$ does not contain the part $1$, and so $L$ is undefined. Hence $\Phi_1((2,2,1))=(3,2)$, whose
crank is three.

The cases (a) and (b) of (L1) do not occur in this path. For example, the state with
$H=(1)$, $P=(5)$ and empty $A_j$ is mapped by (L1)(a) to the state with $H=\emp$, $P=(5)$ and $A_j=(1)$ for
$0\le j\le6$.

\examplehead Let $m=11$, $N=6$ and $\lambda=(2,2,1,1)$, so that $\crk(\lambda)=-2$. We have $B=(2,2)$,
$P=\emp$ and $M=(3,3)$. The path~\eqref{crankpath} consists of $47$ steps. Some of its states are listed in
Table~\ref{tab:eleven}, where $j$ denotes the number of steps and only nonempty partitions are given. In the
listed states, we have $f_2=f_3=b_2=b_3=0$.

\begin{table}[!ht]
\centering\small
\begin{tabular}{@{}rlccl@{}}
\toprule
$j$&Last rule&$e$&$(f_1,b_1)$&Nonempty partitions\\\midrule
0 & &0&$(0,0)$&$M=(3,3)$\\
1 & (R2) &0&$(0,0)$&$M=(3),\ A_{10}=(3)$\\
2 & (L1)(c) &1&$(0,0)$&$M=(3),\ A_1=(3)$\\
3 & (R1) &1&$(0,0)$&$P=(3),\ M=(3)$\\
4 & (L4) &1&$(0,0)$&$D=(1),\ P=(3),\ M=(2)$\\
\addlinespace[3pt]
13 & (S2) &1&$(1,0)$&$A_3=(2),\ A_5=(1),\ A_8=(3)$\\
14 & (L0) &1&$(0,1)$&$A_3=(2),\ A_5=(1),\ A_8=(3)$\\
15 & (S3) &0&$(0,1)$&$A_3=(3,1),\ A_8=(2)$\\
16 & (L0) &0&$(1,0)$&$A_3=(3,1),\ A_8=(2)$\\
17 & (S4) &1&$(0,0)$&$A_3=(2),\ A_8=(4)$\\
\addlinespace[3pt]
47 & (R1) &1&$(0,0)$&$P=(5),\ M=(1)$\\
\bottomrule
\end{tabular}
\caption{Some states on the path from $E_0((2,2,1,1))$ to $E_1((5,1))$ for $m=11$.}\label{tab:eleven}
\end{table}

Hence $\Phi_9((2,2,1,1))=(5,1)$, whose crank is zero. Throughout the path, the color is equal to $9$. The whole procedure in (S4) counts as one application of $R$.

\examplehead The last rule of $R$ does not occur in the above paths. Let $\Delta_s=(s,s-1,\ldots,1)$ for $s\ge0$, where
$\Delta_0=\emp$. The bijection in Lemma~\ref{code} maps $(\Delta_s,\emp,0)$ to $(\emp,s)$ and $(\emp,\Delta_s,1)$ to
$(\emp,-1-s)$. For $m=7$ and $N=12$, consider the state in which only $A_2=A_3=\Delta_3$ are nonempty and all marks and
counters are zero. Then $h_0=h_1=3$. The reflection~\eqref{refl} replaces $h_0$ by $-4$, and so in the new state only
$A_3=A_5=\Delta_3$ are nonempty, and $e=1$. For $m=11$ and $N=50$, consider the state in which all $\tau_i$ and $H$ are empty,
all counters are zero and $(h_0,h_1,h_2,h_3)=(5,1,7,-4)$. Then $y=(33,11,1,-1)^{\mathsf T}$, and the rule (S5) yields
$(-6,1,-4,7)$.

\section{Crank bijections for all five progressions}\label{fiveproof}

In this section, we give a proof of Theorem~\ref{five}. Let $N=5n+a\ge2$, where
$0\le a\le4$. We give a single construction which covers the five rows
of~\eqref{fiveeq}. We first specify the encodings which represent the two sides of each
identity. We then extend the partial involution to certain encodings, and modify the last
step of the full involution. Throughout this section, the colors and the subscripts of the
classes are read modulo $5$.

\subsection{States, signs and endpoints}

We use the states of Section~\ref{states} for $m=5$, that is,
\[
 X=(e,D,P,M,H,A_0,A_1,A_2,A_3,A_4),
\]
where $e\in\{0,1\}$, the partitions $D,A_0,\ldots,A_4$ have distinct parts, and $P,M,H$
are ordinary partitions. Any of these partitions may be empty. The weight, the color and the
original sign of $X$ are given by
\begin{align*}
 w(X)&=|D|+|P|+|M|+5|H|+\sum_{j=0}^4|A_j|=N,\\
 \C(X)&\equiv\ell(P)-\ell(M)+\sum_{j=0}^4j\ell(A_j)-2e\pmod5,\\
 \sigma(X)&=(-1)^{e+\ell(D)+\sum_{j=0}^4\ell(A_j)}.
\end{align*}
For $\lambda\in\B_t$, let $k=\omega(\lambda)$. Recall that the two encodings of $\lambda$ have the
form
\[
 E_e(\lambda)=(e,\emp,P,M,\emp,\emp,\emp,\emp,\emp,\emp).
\]
If $k=0$, then $P=\lambda'$ and $M=\emp$. If $k>0$, then $P$ consists of the parts of
$\lambda$ larger than $k$. In this case, let $B$ consist of the parts of $\lambda$ in the
interval $[2,k]$, and regard $B'$ as a sequence of length $k$ by adding zeros. Then
$M_j=B'_j+1$ for $1\le j\le k$. In both cases, we have
\[
 |P|+|M|=N,\quad \ell(P)-\ell(M)=\crk(\lambda),\quad
 \C(E_e(\lambda))\equiv t-2e,\quad \sigma(E_e(\lambda))=(-1)^e.
\]

We next assign a weight to each color. Let $w_a$ be the function on $\Z/5\Z$ given in
Table~\ref{fiveends}. When $a=4$, the function $w_4$ also depends on the class $i$ on which the
bijection is defined. The function $w_a$ is fixed throughout each path. Let $\X_{N,a}$ be the set of
states $X$ with $w_a(\C(X))\ne0$. For $X\in\X_{N,a}$, define the total sign by
\[
 s_a(X)=\sigma(X)w_a(\C(X)).
\]
Thus the value $w_a(c)=-1$ reverses the original sign, but it does not change the color. In
Table~\ref{fiveends}, the pair $(t,e)$ stands for all the encodings $E_e(\lambda)$ with
$\lambda\in\B_t$. The last column lists the residues $t$ for which the two encodings of the same
partition are paired with each other.

\begin{table}[!ht]
\centering\small
\setlength{\tabcolsep}{5pt}
\begin{tabular}{@{}ccccc@{}}\toprule
$a$&$(w_a(0),\ldots,w_a(4))$&Positive endpoints&Negative endpoints&Paired $t$\\\midrule
0&$(0,0,-1,0,-1)$&$(1,1)$&$(2,0)$&$4$\\
1&$(1,0,-1,0,-1)$&$(0,0),(1,1)$&$(2,0),(2,1)$&$4$\\
2&$(0,-1,0,-1,0)$&$(0,1)$&$(1,0)$&$3$\\
3&$(1,0,0,0,0)$&$(0,0)$&$(2,1)$&none\\
4&$w_4(c)=\mathbf{1}_{c=i}$&$(i,0)$&$(i+2,1)$&none\\
\bottomrule
\end{tabular}
\caption{Color weights and the two endpoint sets for each progression.}\label{fiveends}
\end{table}

We explain how to obtain Table~\ref{fiveends}. For $\lambda\in\B_t$, the encodings
$E_0(\lambda)$ and $E_1(\lambda)$ contribute $w_a(t)$ and $-w_a(t-2)$, respectively. Their sum is
\[
 \Delta_2w_a(t)=w_a(t)-w_a(t-2).
\]
We require that this difference is equal to the coefficient of $M_t$ in the left-hand side
minus the right-hand side of the corresponding identity. Since the repeated addition of $2$
visits all five residues, the differences determine $w_a$ up to a constant. For
$a=0,1,2,3$, the differences are given by
\[
\begin{array}{c|rrrrr}
 a\backslash t&0&1&2&3&4\\\hline
 0&0&1&-1&0&0\\
 1&1&1&-2&0&0\\
 2&1&-1&0&0&0\\
 3&1&0&-1&0&0
\end{array}
\]
and for $a=4$, the difference is $\mathbf1_{t=i}-\mathbf1_{t=i+2}$. The constants in
Table~\ref{fiveends} are chosen so that the last step of the involution below can be applied
to the states in $\X_{N,a}$.

For example, let $a=1$ and $t=2$. Then the colors of the two encodings are $2$ and $0$, and their
total signs are $w_1(2)=-1$ and $-w_1(0)=-1$, respectively. These encodings represent the two
copies of $\B_2$. If $t=4$, then the colors are $4$ and $2$, and the total signs are $-1$ and
$+1$, respectively. These two encodings are paired with each other, and so they do not belong
to the endpoint sets.

\subsection{The partial involution and the recovery of a partition}

We now define a partial involution $L_a$ on $\X_{N,a}$. For a given state, we apply the first
applicable operation described below exactly once. We use the transfer $\T$ of
Section~\ref{tools}. Recall that, for the least allowed size, a part of the partition into
distinct parts takes priority over an equal part of the other partition.

\rulehead{Colored parts}
Suppose that at least one of the partitions $H,A_0,\ldots,A_4$ is nonempty. Let $u$ be the least
part occurring in these partitions. Let $J=\{j:u\in A_j\}$ and $b=\#J$. If $b=0$, then we remove
one part $u$ from $H$ and insert $u$ into every $A_j$. If $b=5$, then we perform the reverse
operation, even if $H$ already contains $u$. In both cases, the total weight of the parts involved
is $5u$, and so the weight is preserved. The color is preserved since
$0+1+2+3+4\equiv0\pmod5$. Moreover, the number of colored parts changes by an odd number, and so
the sign is reversed. If $1\le b\le4$, then we define
\[
 e^*=1-e,\qquad bq\equiv2(1-2e)\pmod5,\qquad J^*=J+q.
\]
We remove $u$ from $A_j$ for all $j\in J$, and then insert $u$ into $A_j$ for all $j\in J^*$. The
change $bq$ of the color cancels the change of $-2e$. For the new state, the same $u$ and the same
$b$ are obtained, and the shift becomes $-q$. Thus, in all cases, this operation is its own
inverse, preserves the weight and the color, and reverses the sign.

\rulehead{Uncolored parts}
Suppose that $H=A_0=\cdots=A_4=\emp$. Let $\delta=\mathbf1_{1\in D}$ and
$k=\ell(M)+\ell(D)-\delta$. If $k=0$, then we transfer a part of size $1$ between $D$ and $P'$ if
possible, and then conjugate the second partition, as in Rule~(L2). Here the condition $N\ge2$ is
sufficient. Indeed, if a part $1$ is removed from $P'$, then $\delta=0$ and $|P'|=N\ge2$, and so the
largest part of $P'$ is unchanged. If a part $1$ is inserted into $P'$, then $|P'|=N-1\ge1$, and
again the largest part of $P'$ is unchanged. Hence $\ell(P)$ is preserved in both cases.

If $k>0$, then we merge the parts of $D$ greater than one and all the parts of $M$ into a weakly
decreasing sequence $v_1,\ldots,v_k$. Here a part of $D$ is placed after the equal parts of $M$.
Let $I$ be the set of positions occupied by the parts of $D$. As
in~\eqref{recon}--\eqref{account}, we have
\begin{align*}
 q_j&=v_j-1-\#\{i\in I:i\ge j\},\qquad B=(q_1,\ldots,q_k)',\\
 N&=k+|B|+\sum_{i\in I}i+|P|+\delta,\qquad
 \C\equiv\ell(P)-k+\#I-2e\pmod5.
\end{align*}
By the convention on equal parts, an entry whose position belongs to $I$ is larger than the next
entry. Moreover, if $k\in I$, then $v_k\ge2$. Thus the integers $q_j$ are nonnegative and weakly
decreasing. We first apply $\T$ to $(I,P)$ with the allowed sizes $1,2,\ldots,k$ if possible.
Otherwise, we transfer a part of size $1$ between $(1^\delta)$ and $B$ if possible. We then
reconstruct $v_j=B'_j+1+\#\{i\in I:i\ge j\}$, and hence $D$ and $M$. The first transfer preserves
$\ell(P)+\#I$, and the second transfer fixes both $\ell(P)$ and $\#I$. It is clear that each
transfer preserves the weight and changes the parity of $\ell(D)$. As shown in
Section~\ref{left}, the same transfer recovers the original state.

\rulehead{Encodings}
Suppose that none of the above transfers applies. If $k>0$, then $I=\emp$, $\delta=0$, all parts of
$P$ exceed $k$, and all parts of $B$ belong to $[2,k]$. In this case, let
$\lambda=P\uplus B\uplus(1^k)$. If $k=0$, let $\lambda=P'$, which contains no ones. By definition,
the state is equal to $E_e(\lambda)$. Let $t$ be the residue of $\crk(\lambda)$ modulo $5$. If $t$
occurs in the last column of Table~\ref{fiveends}, then we replace $e$ by $1-e$ and fix all the
other components. Since $w_a(t)=w_a(t-2)\ne0$, both encodings of $\lambda$ belong to
$\X_{N,a}$, and this operation reverses $s_a$, although it changes the color. If $t$ does not occur
in the last column, then $L_a$ is undefined. Hence $L_a$ is a sign-reversing partial involution on
$\X_{N,a}$, and the states on which it is undefined are exactly the endpoints listed in
Table~\ref{fiveends}.

\subsection{The full involution up to its last step}

We now define an involution $R_a$ on $\X_{N,a}$. We apply the first applicable rule among (R1),
(R2), (R3) and (S1) of Section~\ref{right} with $m=5$. The rule (R1) transfers a part
between $A_1$ and $P$, and the rule (R2) transfers a part between $A_4$ and $M$. The rule (R3) applies
Franklin's involution to a nonexceptional partition $D$, and the rule (S1) transfers a part between
$A_0$ and $\tau$. Here $(\tau,h)$ is the
pair which encodes $(A_2,A_3,e)$ in Lemma~\ref{code}. Each rule preserves the color and the weight,
and reverses $\sigma$ and hence $s_a$. Moreover, the same rule is again the first applicable rule
for the new state.

We recall the encoding in terms of integer positions. We start with the sequence $0,-1,-2,\ldots$,
insert the parts of $A_2$, remove $-u$ for each part $u$ of $A_3$, and remove $0$ if $e=1$. Let
$b_1>b_2>\cdots$ be the resulting sequence. Then
\[
 h=\ell(A_2)-\ell(A_3)-e,\quad \tau_j=b_j-h+j-1,\quad
 b_j=\tau_j+h+1-j.
\]
Let $J=1+h+\max(\{0,|h|\}\cup A_3)$. If we truncate the sequence $b_1,b_2,\ldots$ after $J$ entries
and the sequence $0,-1,-2,\ldots$ after $J-h$ entries, then the two last entries are equal. Thus we
have
\[
 |A_2|+|A_3|=\sum_{j=1}^J b_j-\sum_{j=1}^{J-h}(1-j)
 =|\tau|+\frac{h(h+1)}2.
\]
When (R1) and (R2) do not apply, we have $\C\equiv2h$ and
$\sigma=(-1)^{\ell(D)+\ell(A_0)+h}$. After a transfer in (S1), we decode the new pair $(\tau,h)$,
where $h$ is fixed.

Suppose that none of these rules applies. Then $A_0=\tau=\emp$ and $D$ is exceptional. We encode $D$
by an integer $r$ as follows. Let $r=0$ if $D=\emp$, let $r=-t$ if $D=(2t-1,\ldots,t)$, and let
$r=t$ if $D=(2t,\ldots,t+1)$, where $t\ge1$. Then $|D|=r(3r+1)/2$, which is congruent to $0$, $1$ or
$2$ modulo $5$. Hence we have
\begin{equation}\label{fivehr}
 N=5|H|+\frac{r(3r+1)}2+\frac{h(h+1)}2,\qquad
 \C\equiv2h,\qquad \sigma=(-1)^{r+h}.
\end{equation}
In the last step of $R_a$, the partition $H$ is fixed. Let $x=2h+1$ and $y=6r+1$.
Then~\eqref{fivehr} becomes
\begin{equation}\label{fivenorm}
 3x^2+y^2=24(N-5|H|)+4,\quad
 \C\equiv x-1,\quad \sigma=(-1)^{(x-1)/2+(y-1)/6}.
\end{equation}
After each change of coordinates, we recover $h=(x-1)/2$ and $r=(y-1)/6$, and hence the partition
$D$ and the triple $(A_2,A_3,e)$ which corresponds to $(\emp,h)$. Define $S_0(x,y)=(-x,y)$. This
reflection sends $h$ to $-1-h$, preserves the weight and reverses $\sigma$.

\subsection{The final step for each progression}

\rulehead{The cases $a=0,3,4$}
Since the squares modulo $5$ are $0,1,4$, it follows from~\eqref{fivenorm} and
Table~\ref{fiveends} that
\[
\begin{array}{ccc}
\toprule
 a&\text{Possible }x\bmod5&\text{Retained }x\bmod5\\
\midrule
 0&0,\ \pm1&0\\
 3&0,\ \pm2&\text{none}\\
 4&0&0\text{ if }i=4,\ \text{none otherwise}\\
\bottomrule
\end{array}
\]
where a residue is said to be retained if the corresponding color has nonzero weight. For
example, when $a=0$, the colors $2$ and $4$ have nonzero weights, and they require $x\equiv3$ and
$x\equiv0$, respectively. Only $0$ occurs among $0,\pm1$. Thus every state in $\X_{N,a}$ which
reaches this step satisfies $x\equiv0\pmod5$. We apply $S_0$ to such a state. This preserves the
color and reverses $s_a$. For $a=4$, this is exactly the reflection~\eqref{refl}.

\rulehead{The cases $a=1,2$}
In these cases, $24a+4$ is congruent to $3$ and $2$ modulo $5$, respectively, and so
$x\not\equiv0\pmod5$. Since $x$ and $y$ are odd, there is a unique $\eta\in\{1,-1\}$ such that
$x\equiv\eta y\pmod4$. Define
\begin{equation}\label{fiveT}
 T_0(x,y)=(x',y')=
 \left(\frac{x+\eta y}{2},\frac{3\eta x-y}{2}\right).
\end{equation}
If $w_a(x'-1)\ne0$, then we apply $T_0$. Otherwise, we apply $S_0T_0$.

We proceed to verify this rule. Both numerators in~\eqref{fiveT} are congruent to $2$ modulo $4$,
and $2y'\equiv-y\equiv-1\pmod3$. Hence $x'$ and $y'$ are odd, and $y'\equiv1\pmod6$. By a direct
calculation, we have
\[
 3x'^2+y'^2=3x^2+y^2,\qquad x'-\eta y'=-(x-\eta y).
\]
Thus the same $\eta$ is obtained for $(x',y')$. Since the matrix in~\eqref{fiveT} squares to the
identity, we see that $T_0$ is an involution. Moreover, if we replace $x$ by $-x$, then $\eta$ is
replaced by $-\eta$, and so $S_0T_0=T_0S_0$. The change of the exponent of $\sigma$ is
\[
 \frac{x'-x}{2}+\frac{y'-y}{6}=\frac{(\eta-1)(x+y)}4.
\]
If $\eta=1$, then it is zero. If $\eta=-1$, then $4\mid x+y$, and so it is even. Hence $T_0$
preserves the original sign.

To determine the change of the total sign, define
\[
 d_a(u)=w_a(u-1)-w_a(-u-1).
\]
For $u\not\equiv0\pmod5$, exactly one of the colors $u-1$ and $-u-1$ has nonzero weight. Hence
exactly one element of the pair $\{(x,y),(-x,y)\}$ corresponds to a state in $\X_{N,a}$. The total
sign of this state is $\sigma(x,y)d_a(x)$, whether or not it corresponds to $(x,y)$. Since $d_a$ is
an odd function and $T_0$ commutes with $S_0$, it suffices to consider $x\equiv1,2\pmod5$. Let $z$ be
the residue of $\eta y$ modulo $5$. By the relations $3x^2+z^2\equiv24a+4$ and $2x'\equiv x+z$, all
the possible cases are given as follows.
\[
\begin{array}{ccc}
\toprule
 a&(d_a(1),d_a(2),d_a(3),d_a(4))&(x,z,x')\bmod5\\
\midrule
1&(1,1,-1,-1)&(1,0,3),\ (2,1,4),\ (2,4,3)\\
2&(1,-1,1,-1)&(1,2,4),\ (1,3,2),\ (2,0,1)\\
\bottomrule
\end{array}
\]
In every case, we see that $d_a(x')=-d_a(x)$. In particular, even when only $T_0$ is applied, the
change of the color reverses the total sign. The map $T_0$ induces an involution on the pairs
$\{(x,y),(-x,y)\}$. By choosing the unique element of the image pair which corresponds to a state in
$\X_{N,a}$, we obtain an involution on the states which reach this step. After the decoding, all the
earlier rules remain inapplicable. Hence the involution $R_a$ is defined on every state in
$\X_{N,a}$ and reverses $s_a$.

\subsection{Completion of the proof}

We are now in a position to prove Theorem~\ref{five}.

\begin{proof}[Proof of Theorem \ref{five}]
Assume first that $N\ge2$. Given a partition in the domain of the bijection, we start with the
corresponding positive endpoint in Table~\ref{fiveends}, and apply $R_a,L_a,R_a,L_a,\ldots$ until
$L_a$ is undefined. Since $\X_{N,a}$ is finite, by Lemma~\ref{paths} we obtain a path of odd length
which begins and ends with $R_a$. Since every step reverses $s_a$, the last state is a negative
endpoint. We define the image to be the partition encoded by this state. When $a=1$, we also keep
the mark $e$ of this state as the second coordinate. Conversely, starting with this negative endpoint
and applying $R_a$ first, we traverse the same path in the reverse direction. Therefore, the two
columns of endpoints in Table~\ref{fiveends} give exactly the bijections in~\eqref{fiveeq}.

For $a=4$, the repeated addition of $2$ visits the residues $0,2,4,1,3$ in succession. Hence the five
classes have the same size and $p(5n+4)=5M_0$.

It remains to consider $N=0$ and $N=1$. For $N=0$, the empty partition has crank zero. For $N=1$, the
only partition $(1)$ has crank $-1$. In both cases, the two sets in the corresponding row
of~\eqref{fiveeq} are empty. This completes the proof.
\end{proof}

\examplehead
Let $N=6$ and $\lambda=(3,2,1)$. Then $k=1$, $P=(3,2)$, $M=(1)$ and $t=1$. The corresponding positive
endpoint has $e=1$, color $4$ and total sign $(-1)w_1(4)=+1$. The first application of $R_1$ moves the
part $2$ from $P$ to $A_1$. The next application of $L_1$ moves this part from $A_1$ to $A_4$ and
changes $e$ to $0$, where the color of the state is still $4$. After $197$ steps, we arrive at
$E_0((2^3))$. The complete bijection for $N=6$ is given by
\[
\begin{array}{cccc}
\toprule
 \lambda & (t,e)\text{ at the start} & (\mu,e)\text{ at the end} & \text{Steps}\\
\midrule
 (5,1)&(0,0)&((3,1^3),1)&279\\
 (6)&(1,1)&((2^3),1)&317\\
 (3,2,1)&(1,1)&((2^3),0)&197\\
 (2,1^4)&(1,1)&((3,1^3),0)&477\\
\bottomrule
\end{array}
\]
Both $(2^3)$ and $(3,1^3)$ have crank congruent to $2$ modulo $5$. Each of them occurs once with each
label, which agrees with $1+3=2\cdot2$.

\section{Cycles on partitions with a marked smallest part}\label{marked}

In this section, we prove Corollary~\ref{markedcor}. Let $m=5$ or $7$, and let $N=mn+d_m$. We first
describe the permutation $\Omega_m$ in four steps. We then construct the bijections used in this
description.

\subsection{The construction of \texorpdfstring{$\Omega_m$}{the permutation}}

Let $d=d(\lambda)=\max\{i:\lambda_i\ge i\}$ be the side of the Durfee square of $\lambda$. Define the
following three sets
\begin{equation}\label{rowsets}
\begin{aligned}
 \Equal_N&=\{(\lambda,s,t):\lambda\in\PP(N),\
              1\le s\le t\le\ell(\lambda),\ \lambda_s=\lambda_t\},\\
 \Below_N&=\{(\lambda,s,t)\in\Equal_N:s>d(\lambda)\},\\
 \Double_N&=\Equal_N\setminus\Below_N.
\end{aligned}
\end{equation}
The indices $s$ and $t$ distinguish the occurrences of equal parts. We note that only the first index of
an element of $\Double_N$ is required to be at most $d$. For example, $((2^3,1^3),2,3)$ belongs to
$\Double_9$. Moreover, define
\begin{equation}\label{ranklabels}
 f(x)=\frac{x(x-1)}2,\qquad
 \W_N=\{(\lambda,z):\lambda\in\PP(N),\ 1\le z\le f(r(\lambda))\}.
\end{equation}
Clearly, $f(x)\ge0$ for every integer $x$, including negative integers.

We write the cycles of $S$ and the cycles of $T_c$ as
\[
 \rho_i=S^i\rho_0\quad(\rho_0\in\A_0),\qquad
 \gamma_i=T_c^i\gamma_0\quad(\gamma_0\in\B_0),\qquad 0\le i<m.
\]
Then the rank of $\rho_i$ is congruent to $i$ and the crank of $\gamma_i$ is congruent to $2i$ modulo
$m$. Recall that $T_c$ is defined by~\eqref{close}. We arrange the cycles in each family in
decreasing lexicographic order of their first entries.

\rulehead{Step 1} Let $F_{\rm cell}$ be the bijection in Lemma~\ref{celllemma}. We construct a table
$H$ as follows. For each crank cycle and then for $v=1,\ldots,N$, we add the row
\begin{equation}\label{initialH}
 \bigl(F_{\rm cell}^{-1}(\gamma_0,v),\ldots,
       F_{\rm cell}^{-1}(\gamma_{m-1},v)\bigr).
\end{equation}
The columns are numbered from $0$ to $m-1$.

\rulehead{Step 2} For each rank cycle, we divide its labels $(\rho_i,z)$ into ordered blocks of $m$ by
the rule in Subsection~\ref{tails}. We then apply the bijection $G:\W_N\to\Below_N$ in
Lemma~\ref{Glemma} to each entry of each block.

\rulehead{Step 3} We consider the resulting blocks in order. For a block $(b_0,\ldots,b_{m-1})$, let $h$
be the row which contains $b_0$ in the current table. The row index $h$ is fixed in what follows. For
$j=0,\ldots,m-1$, we locate $b_j$ in the current table and interchange it with $H_{h,j}$. If $b_j$ is
already in this position, then the table is unchanged. After these $m$ interchanges, we delete the row
$h$. The other rows are kept in their original order.

\rulehead{Step 4} Let $\Delta:\Marked_N\to\Double_N$ be the bijection in Lemma~\ref{doublelemma}. For
$x\in\Marked_N$, let $(h,i)$ be the position of $\Delta(x)$ in the remaining table. Define
\begin{equation}\label{nextmark}
 \Omega_m(x)=\Delta^{-1}\bigl(H_{h,\,i+1\bmod m}\bigr).
\end{equation}

Thus $\Omega_m$ maps each marked partition to the next entry of the same row, where the last column is
followed by the column zero.

\subsection{From a pair of equal rows to a cell}

The following lemma gives the bijection $F_{\rm cell}$ in Step~1.

\begin{lemma}\label{celllemma}
There is a bijection $F_{\rm cell}:\Equal_N\longrightarrow
\PP(N)\times\{1,\ldots,N\}$.
\end{lemma}

\begin{proof}
We number the cells of each Ferrers diagram from left to right along successive rows, starting with the
top row. Given $(\lambda,s,t)\in\Equal_N$, let
\[
 k=\lambda_s,\qquad p=\max\{i:\lambda_i=k\},\qquad
 w=p-s+1,\qquad j=t-s+1.
\]
We replace the last $w$ rows of length $k$ by $k$ rows of length $w$, and sort the parts to obtain a
partition $\mu$. Since both sets of rows contain $kw$ cells, we have $\mu\in\PP(N)$. Consider the $k$-th
row from the top among all rows of length $w$ in $\mu$, and let $v$ be the number of its $j$-th cell.
Define $F_{\rm cell}(\lambda,s,t)=(\mu,v)$. This is well defined, since $\mu$ has at least $k$ rows of
length $w$ and $1\le j\le w$.

Conversely, given $(\mu,v)$, the cell $v$ determines its row length $w$, the index $k$ of its row among
the rows of length $w$, and its column $j$. We replace $k$ copies of $w$ by $w$ copies of $k$, and sort
the parts to obtain a partition $\lambda$. Let $s$ be the index of the first of the last $w$ rows of
length $k$, and let $t=s+j-1$. It is easy to check that this recovers all three parameters, even when
$k=w$ or there are other rows of length $w$. The case $s=t$ corresponds to $j=1$. This completes the
proof.
\end{proof}

For example, we have
\[
 F_{\rm cell}((3,2^3),2,3)=((3^3),5),\qquad
 F_{\rm cell}((3^2,2^3),3,4)=((3^4),5).
\]
In both cases, $(k,w,j)=(2,3,2)$. Since the crank cycles cover $\PP(N)$ exactly once, we see that the
table~\eqref{initialH} contains each element of $\Equal_N$ exactly once and has $Np(N)/m$ rows.

\subsection{From rank labels to pairs below the Durfee square}

We now construct the bijection $G$ in Step~2. Let $\lambda$ be a partition of $N$. Let $\alpha$ be the
partition formed by the columns to the right of the Durfee square, and let $\beta$ be the partition formed
by the rows below it. Both $\alpha$ and $\beta$ have parts at most $d$. Let
$a=\ell(\alpha)$ and $b=\ell(\beta)$. Then we have
\[
 N=d^2+|\alpha|+|\beta|,\qquad r(\lambda)=(d+a)-(d+b)=a-b.
\]
Denote the columns by $R_1,\ldots,R_a$ from left to right and the rows by $D_1,\ldots,D_b$ from top to
bottom. We refer to these columns and rows as strips.

\begin{lemma}\label{Glemma}
There is a bijection $G:\W_N\longrightarrow\Below_N$.
\end{lemma}

\begin{proof}
A positive object is a partition $\lambda$ of $N$ together with a marked pair $(R_p,R_q)$ with $p<q$ or
a marked pair $(D_p,D_q)$ with $p\le q$. A negative object is a partition $\lambda$ of $N$ together with
a marked pair $(R_i,D_j)$. We construct two matchings, each of which pairs every negative object with a
positive object.

\rulehead{The index matching $I$}
The partition $\lambda$ is fixed. Define
\[
 I(R_i,D_j)=
 \begin{cases}
   (R_j,R_i),&i>j,\\
   (D_i,D_j),&i\le j.
 \end{cases}
\]
It is easy to see that $(R_p,R_q)$ is in the image of $I$ if and only if $p\le b$. Similarly, $(D_p,D_q)$ is in
the image of $I$ if and only if $p\le a$. Hence the unmatched positive objects are
\[
 (R_p,R_q),\quad b<p<q\le a,\qquad\text{or}\qquad
 (D_p,D_q),\quad a<p\le q\le b.
\]
If $a>b$, then there are $\binom{a-b}{2}$ of them. If $a\le b$, then there are $\binom{b-a+1}{2}$ of
them. In both cases, their number is equal to $f(a-b)$. We list these pairs in increasing lexicographic
order of $(p,q)$ and identify the $z$-th pair with $(\lambda,z)$.

\rulehead{The length matching $J_{\rm len}$}
Assume first that the two marked strips have different lengths. We interchange between the two sides all
strips of the smaller marked length. The mark on such a strip is moved with it, and its index within that
length is unchanged. We then sort both lists, where the order within each length is preserved. It is clear
that exactly one mark changes sides. Since the marked lengths are unchanged, applying the same operation
again we recover the original object. The Durfee square is also unchanged, since every strip has length at
most $d$.

Assume next that both marked strips have length $k$. We number the strips of length $k$ separately on each
side. Suppose that there are $A$ such strips on the right, and that a negative object marks the $p$-th one
on the right and the $j$-th one below. We move $j$ strips of length $k$ from below to the right, and mark
the $p$-th and the $(A+1)$-st ones on the right. This is possible since $p\le A<A+1\le A+j$. Conversely,
suppose that there are $U$ strips of length $k$ on the right, and that the $p$-th and the $q$-th ones are
marked, where $p<q$. We move $U-q+1$ of them to the bottom, and mark the $p$-th one on the right and the
$(U-q+1)$-st one below. Since $U=A+j$ and $q=A+1$, we recover $j=U-q+1$ and $A=q-1$. Therefore, the
unmatched positive objects are exactly the pairs of strips of equal length below the Durfee square. In terms
of the rows of $\lambda$, the pair $(D_p,D_q)$ corresponds to $(\lambda,d+p,d+q)\in\Below_N$.

\rulehead{The alternating path}
Given $(\lambda,z)\in\W_N$, we start with the corresponding positive object, and apply
$J_{\rm len}^{-1}$ and then $I$ repeatedly until $J_{\rm len}^{-1}$ is undefined. Consider the finite
graph formed by the two matchings. Every negative vertex is incident with one edge of each kind. If the
starting vertex is not isolated, then it has degree one, and so its component is a path. Each time we
arrive at a positive vertex, we use an edge of $I$. Hence the other endpoint of the path is not incident
with an edge of $J_{\rm len}$, and it represents an element of $\Below_N$. If the starting vertex is
isolated, then it represents both endpoints. Traversing the path in the reverse direction by $I^{-1}$ and
$J_{\rm len}$, we obtain the inverse of $G$. This completes the proof.
\end{proof}

For example, let $\lambda=(N)$ with $N=4$ or $5$. The first unmatched pair is $(R_1,R_2)$, and there are
$N-1$ columns of length one. Moving $N-2$ columns below the Durfee square, we obtain the pair
$(R_1,D_{N-2})$ on $(2,1^{N-2})$. Applying $I$, we obtain $(D_1,D_{N-2})$, which is a pair of strips of
equal length. Thus we have
\[
 G((4),1)=((2,1^2),2,3),\qquad G((5),1)=((2,1^3),2,4).
\]

\subsection{Grouping the labels and deleting rows}\label{tails}

We next give the rule in Step~2 which divides the labels into blocks. For a rank cycle
$(\rho_0,\ldots,\rho_{m-1})$, let $r_i=r(\rho_i)$. We note that $f(r_i)$ is computed from the integer
$r_i$, and not from its residue modulo $m$. We divide the list
$(\rho_i,1),\ldots,(\rho_i,f(r_i))$ from the beginning into consecutive blocks of $m$, and denote the
remaining ordered list by $T_i$. The complete blocks are arranged in increasing order of $i$, and for each
$i$ in increasing order of the first label. Since $2$ is invertible modulo $m$, we have
\[
 |T_i|\equiv f(i)\pmod m,\qquad 0\le |T_i|<m.
\]
The remaining blocks are given in order as follows, where the juxtaposition of lists means their
concatenation.
\[
\begin{array}{c@{\qquad}c@{\qquad}l}
 \toprule
 m & (|T_0|,\ldots,|T_{m-1}|)&\text{Remaining blocks}\\
 \midrule
 5&(0,0,1,3,1)&T_2T_3T_4\\
 7&(0,0,1,3,6,3,1)&T_2T_4,\quad T_3T_5T_6\\
 \bottomrule
\end{array}
\]
For $m=5$, the sizes satisfy $1+3+1=5$. For $m=7$, they satisfy $1+6=7$ and $3+3+1=7$. In both cases, the
divisibility of the total size by $m$ also follows from $\sum_{i=0}^{m-1}f(i)=\binom m3$. It is clear that
every label is used exactly once. Hence, applying $G$ to each entry, we obtain disjoint ordered blocks which
cover $\Below_N$.

\begin{lemma}\label{deletion}
After Step~3, the remaining rows of $H$ contain each element of $\Double_N$
exactly once and have $m$ entries each.
\end{lemma}

\begin{proof}
We proceed by induction on the number of deleted blocks. Before any deletion, each element of $\Equal_N$
occurs exactly once. Suppose that the table contains exactly the elements which do not belong to the blocks
already deleted, and that each of them occurs exactly once. Then all entries of the next block are still in
the table. When we move $b_j$, the first $j$ positions of the row $h$ contain $b_0,\ldots,b_{j-1}$. Since
none of them is equal to $b_j$, these positions are unchanged. Moreover, each interchange is a permutation of
the entries of the table. Hence, when we delete the row $h$, we remove exactly the current block. This proves
the induction step. At the end, all elements of $\Below_N$ have been removed, and no remaining row has lost a
position. This completes the proof.
\end{proof}

\subsection{Recovering a marked smallest part}

It remains to construct the bijection $\Delta$ in Step~4. We use the bijection of Chen, Ji and
Zang~\cite[Section~3, Theorems~3.1 and~3.3]{CJZ1}. By conjugating the intermediate diagrams, we write it in
terms of rows instead of columns. For completeness, we give both directions. Define
\[
 \mathcal V_N=\{(\lambda,s,t):\lambda\in\PP(N),\
          1\le s\le d(\lambda),\ 1\le t\le\ell(\lambda)\}.
\]
We identify $\lambda[u]$ with $(\lambda,1,\ell(\lambda)-\nu(\lambda)+u)$. Thus $\Marked_N$ and $\Double_N$
are subsets of $\mathcal V_N$.

\begin{lemma}\label{doublelemma}
There is a bijection $\Delta:\Marked_N\longrightarrow\Double_N$.
\end{lemma}

\begin{proof}
We first describe two operations on the triples in $\mathcal V_N$, and then show that they are inverse to
each other.

\rulehead{From a mark to a pair}
We start with the triple corresponding to $\lambda[u]$. For a triple $(\lambda,s,t)$, we stop if $s\le t$
and $\lambda_s=\lambda_t$. Otherwise, let
\[
 k=\lambda_s,\qquad p=\max\{i:\lambda_i=k\},\qquad w=p-s+1.
\]
Then $t$ does not belong to $[s,p]$. We delete the rows $s,\ldots,p$ to obtain $\delta$, where zeros are
added if necessary. We then add $w$ cells to each of the first $k$ rows of $\delta$ to obtain $\mu$, and
continue with the triple $(\mu,a,b)$, where
\begin{equation}\label{forwardmark}
 a=1+\delta_k,\qquad
 b=\begin{cases}t,&t<s,\\ t-w,&t>p.\end{cases}
\end{equation}

We show that $(\mu,a,b)\in\mathcal V_N\setminus\Marked_N$. Since the deleted rectangle and the added
rectangle have the same area, we have $\mu\in\PP(N)$. From $s\le d(\lambda)$, we see that $s\le k$. Exactly
$s-1$ rows of $\delta$ have length at least $k$, and so $a\le k$. Moreover, we have $\mu_k=a-1+w$ and
$\mu_{k+1}\le a-1$. Hence the column $a$ of $\mu$ has height $k$, and $a\le d(\mu)$. If $a=1$, then
$\delta_k=0$ and the shortest rows of $\mu$ have length $w$. Since the row $b$ comes from a nonempty row of
$\delta$, it is longer than $w$. Thus, in all cases, the new triple does not belong to $\Marked_N$.

\rulehead{From a pair to a mark}
We start with an element of $\Double_N$. For a triple $(\mu,a,b)$, we stop if $a=1$ and
$\mu_b=\mu_{\ell(\mu)}$. In this case, the mark is given by $u=b-\ell(\mu)+\nu(\mu)$. Otherwise, let
$k=\mu'_a$ and $w=\mu_k-a+1$. We delete the $w$ columns $a,\ldots,\mu_k$, all of which have height $k$, to
obtain $\delta$, where empty rows are discarded. We then insert $w$ copies of $k$ after the last row of
length at least $k$, or at the top if there is no such row. Denote the resulting partition by $\lambda$. We
continue with the triple $(\lambda,s,t)$, where
\begin{equation}\label{backwardmark}
 s=1+\#\{i:\delta_i\ge k\},\qquad
 t=\begin{cases}b,&b<s,\\ b+w,&b\ge s.\end{cases}
\end{equation}

We show that $(\lambda,s,t)\in\mathcal V_N\setminus\Double_N$. Clearly, we have $k\ge a$ and
$\delta_k=a-1<k$, where missing parts are regarded as zero. Thus $s\le k$. Together with $\lambda_s=k$, this
implies that $s\le d(\lambda)$. Empty rows can occur only if $a=1$. In this case, they come from the shortest
rows of $\mu$, and by the stopping rule the row $b$ is not one of them. Moreover, the new index $t$ does not
belong to the inserted block, whose last row is the last copy of $k$. Hence the new triple does not belong to
$\Double_N$.

\rulehead{The inverse maps}
The first operation gives $\mu'_a=k$ and $\mu_k-a+1=w$, and so the second operation deletes exactly the
columns which have just been added. Conversely, since the new rows are inserted after all parts of size at
least $k$, they are the last $w$ copies of $k$. Moreover, by~\eqref{forwardmark} and~\eqref{backwardmark},
the changes of the index of the distinguished row are also inverse to each other. Consequently, a single step
of the first operation is a bijection
\[
 \mathcal V_N\setminus\Double_N\longrightarrow
 \mathcal V_N\setminus\Marked_N.
\]
Consider the directed graph of this bijection. The indegree and the outdegree of each vertex are at most one.
Since an element of $\Marked_N$ has no predecessor, the path starting with it cannot enter a cycle. Since the
graph is finite, this path ends with an element of $\Double_N$. Reversing the path, we obtain the inverse
map. If an element belongs to both $\Marked_N$ and $\Double_N$, then the path has length zero. This completes
the proof.
\end{proof}

\subsection{Proof of Corollary \ref{markedcor}}

We are now in a position to prove Corollary~\ref{markedcor}.

\begin{proof}[Proof of Corollary \ref{markedcor}]
For every remaining row $h$, define
\[
 x_{h,i}=\Delta^{-1}(H_{h,i}),\qquad
 \C_i=\{x_{h,i}:h\text{ is a remaining row}\}.
\]
By Lemma~\ref{deletion} and Lemma~\ref{doublelemma}, every marked partition has a unique position $(h,i)$.
By~\eqref{nextmark}, the map $\Omega_m$ sends $x_{h,i}$ to $x_{h,i+1}$, where the subscript $i+1$ is taken
modulo $m$. Moving one position to the left, we obtain the inverse map. Since the $m$ entries in a row are
distinct, every orbit has length $m$. Moreover, each column contains exactly one element of each orbit. By
Lemma~\ref{celllemma}, Lemma~\ref{Glemma} and Lemma~\ref{doublelemma}, we deduce that
\[
 \#\C_i
 =\frac{\#\Equal_N-\#\Below_N}{m}
 =\frac{Np(N)-\sum_{\lambda\in\PP(N)} f(r(\lambda))}{m}
 =\frac{\spt(N)}{m}.
\]
This proves~\eqref{markrel} and both congruences in~\eqref{andrewsmarked}.
\end{proof}

It should be noted that the order of the interchanges affects $\Omega_m$, although it does not affect the
number of remaining rows.

\subsection{The five-cycles and seven-cycles in small cases}\label{markedexamples}

In this subsection, we give three examples of Corollary~\ref{markedcor}. In the first two examples, we write
$A_{st}$ for $(A,s,t)$, and use the same convention for the other letters. The subscript of a pair records
the row indices, whereas a number in square brackets records a marked occurrence of the smallest part. Each
row of marked partitions is read cyclically.

\examplehead Let $m=5$ and $N=4$, and let
\[
 (A,B,C,D,E)=\bigl((1^4),(2,1^2),(2^2),(3,1),(4)\bigr).
\]
The rank cycle is $(C,D,A,E,B)$ and the crank cycle is $(D,C,E,A,B)$. The initial table and the remaining
rows, with their original row numbers, are given by
\[
\begin{array}{c|ccccc}
 v&0&1&2&3&4\\ \hline
 1&A_{22}&B_{22}&A_{11}&A_{44}&A_{33}\\
 2&A_{23}&B_{23}&A_{12}&B_{11}&A_{34}\\
 3&A_{24}&C_{11}&A_{13}&D_{11}&B_{33}\\
 4&D_{22}&C_{12}&A_{14}&E_{11}&C_{22}
\end{array}
\quad\longrightarrow\quad
\begin{array}{c|ccccc}
 v&0&1&2&3&4\\ \hline
 3&A_{11}&C_{11}&A_{13}&D_{11}&B_{11}\\
 4&A_{12}&C_{12}&A_{14}&E_{11}&C_{22}
\end{array}
\]
The ranks are $0,1,-3,3,-1$, and so the numbers of labels are $0,0,6,3,1$, respectively. The first five labels
of $A$ form one block. The last label of $A$, the three labels of $E$ and the label of $B$ form the other
block. Applying $G$, we obtain the two blocks
\[
 (A_{22},A_{23},A_{24},A_{33},A_{34}),\qquad
 (A_{44},B_{23},D_{22},B_{22},B_{33}).
\]
For the first block, we interchange $B_{22}$ with $A_{23}$ and $A_{11}$ with $A_{24}$. Moving $A_{33}$ and then
$A_{34}$ to their positions, we also move $A_{44}$ to the second row. Hence the two deletions remove the first
two rows. Applying $\Delta^{-1}$ to the remaining entries, we obtain the two cycles in
Table~\ref{tab:markedfour}.

\begin{table}[!ht]
\centering
\begin{tabular}{@{}ccccc@{}}\toprule
$\C_0$&$\C_1$&$\C_2$&$\C_3$&$\C_4$\\\midrule
$(1^4)[1]$&$(2^2)[1]$&$(1^4)[3]$&$(2,1^2)[1]$&$(3,1)[1]$\\
$(1^4)[2]$&$(2^2)[2]$&$(1^4)[4]$&$(4)[1]$&$(2,1^2)[2]$\\
\bottomrule
\end{tabular}
\caption{The two five-cycles on $\Marked_4$.}\label{tab:markedfour}
\end{table}

\examplehead Let $m=7$ and $N=5$, and let
\[
 (A,B,C,D,E,U,V)=\bigl((1^5),(2,1^3),(2^2,1),(3,1^2),(3,2),(4,1),(5)\bigr).
\]
By the crank cycle $(U,A,B,D,C,E,V)$, we obtain the initial table
\[
 \begin{array}{c|ccccccc}
 v&0&1&2&3&4&5&6\\ \hline
 1&A_{22}&A_{55}&A_{44}&A_{33}&B_{33}&B_{22}&A_{11}\\
 2&A_{23}&B_{11}&A_{45}&A_{34}&B_{34}&B_{23}&A_{12}\\
 3&A_{24}&D_{11}&B_{44}&A_{35}&C_{11}&B_{24}&A_{13}\\
 4&A_{25}&U_{11}&C_{22}&D_{33}&C_{12}&D_{22}&A_{14}\\
 5&U_{22}&V_{11}&E_{11}&E_{22}&C_{33}&D_{23}&A_{15}
 \end{array}
\]
For the rank cycle, we have
\[
 \begin{array}{c|rrrrrrr}
 \rho_i&D&E&U&A&V&B&C\\ \hline
 r_i&0&1&2&-4&4&-2&-1\\
 f(r_i)&0&0&1&10&6&3&1\\
 |T_i|&0&0&1&3&6&3&1
 \end{array}
\]
The first seven labels of $A$ form one block. The other two blocks come from $(U,V)$ and $(A,B,C)$,
respectively. Their images under $G$ are, in order,
\[
 \begin{gathered}
 (A_{22},A_{23},A_{24},A_{25},A_{33},A_{34},A_{35}),\\
 (B_{22},B_{24},D_{23},U_{22},D_{33},B_{23},D_{22}),\\
 (A_{44},A_{45},A_{55},B_{33},B_{34},B_{44},C_{33}).
 \end{gathered}
\]
In the first row, the entries $A_{55}$ and $A_{44}$ are replaced by $A_{23}$ and $A_{24}$, respectively. After
the first deletion, $B_{22}$ lies in the second row. After the second deletion, $A_{44}$ lies in the third row.
The remaining rows are given by
\[
 \begin{array}{c|ccccccc}
 v&0&1&2&3&4&5&6\\ \hline
 4&A_{11}&U_{11}&C_{22}&C_{11}&C_{12}&A_{12}&A_{14}\\
 5&B_{11}&V_{11}&E_{11}&E_{22}&A_{13}&D_{11}&A_{15}
 \end{array}
\]
For instance, $(2,1^3)[2]$ corresponds to $((2,1^3),1,3)$. Removing the first row and adding one cell to each
of the first two remaining rows, we obtain $C_{22}$. The next entry in its row is $C_{11}$. Replacing the first
column by a row of length three, we have $\Delta^{-1}(C_{11})=(3,1^2)[1]$. Thus
$\Omega_7((2,1^3)[2])=(3,1^2)[1]$, as shown in Table~\ref{tab:markedfive}.

\begin{table}[!ht]
\centering\small
\setlength{\tabcolsep}{4pt}
\begin{tabular}{@{}ccccccc@{}}\toprule
$\C_0$&$\C_1$&$\C_2$&$\C_3$&$\C_4$&$\C_5$&$\C_6$\\\midrule
$(1^5)[1]$&$(2,1^3)[1]$&$(2,1^3)[2]$&$(3,1^2)[1]$&$(3,1^2)[2]$&$(1^5)[2]$&$(1^5)[4]$\\
$(4,1)[1]$&$(5)[1]$&$(2^2,1)[1]$&$(2,1^3)[3]$&$(1^5)[3]$&$(3,2)[1]$&$(1^5)[5]$\\
\bottomrule
\end{tabular}
\caption{The two seven-cycles on $\Marked_5$.}\label{tab:markedfive}
\end{table}

\examplehead Let $m=5$ and $N=9$. The six rank cycles in Table~\ref{tab:nine} give $190$ labels, and the crank
cycles give $270$ entries. Hence there are $54-38=16$ remaining rows. Applying $\Delta^{-1}$, we obtain all of
them in Table~\ref{tab:markednine}. For example, starting with the first entry of the third row, we have
\[
 ((5,2,1^2),1,4)\longmapsto ((3,2^2,1^2),1,3)
 \longmapsto ((3^2,2,1),2,2).
\]
The last triple belongs to $\Double_9$. The next entry in the remaining table corresponds to $(2,1^7)[6]$, and
so $\Omega_5((5,2,1^2)[2])=(2,1^7)[6]$.

\begin{table}[!ht]
\centering\small
\renewcommand{\arraystretch}{1.12}
\begin{tabular}{@{}rccccc@{}}\toprule
 & $\C_0$&$\C_1$&$\C_2$&$\C_3$&$\C_4$\\\midrule
1&$(4,1^5)[4]$&$(3,2^3)[3]$&$(4,1^5)[2]$&$(3,2^2,1^2)[2]$&$(1^9)[7]$\\
2&$(3^2,1^3)[1]$&$(3^3)[3]$&$(4,3,1^2)[2]$&$(2^3,1^3)[1]$&$(3,2^2,1^2)[1]$\\
3&$(5,2,1^2)[2]$&$(2,1^7)[6]$&$(3^2,2,1)[1]$&$(2^2,1^5)[3]$&$(5,2^2)[2]$\\
4&$(1^9)[6]$&$(6,1^3)[2]$&$(5,2^2)[1]$&$(1^9)[9]$&$(4,2,1^3)[2]$\\
5&$(3,2^3)[2]$&$(6,1^3)[3]$&$(3,2,1^4)[1]$&$(5,1^4)[1]$&$(4,2,1^3)[3]$\\
6&$(5,3,1)[1]$&$(4,1^5)[3]$&$(3,2,1^4)[2]$&$(2^2,1^5)[1]$&$(3^3)[1]$\\
7&$(3,1^6)[5]$&$(3,1^6)[3]$&$(3,1^6)[6]$&$(3,1^6)[1]$&$(3^3)[2]$\\
8&$(2,1^7)[4]$&$(5,2,1^2)[1]$&$(6,1^3)[1]$&$(5,1^4)[2]$&$(4,1^5)[1]$\\
9&$(3,1^6)[4]$&$(2,1^7)[5]$&$(3,2^3)[1]$&$(5,1^4)[3]$&$(4,3,1^2)[1]$\\
10&$(2^3,1^3)[2]$&$(3,2,1^4)[3]$&$(2^2,1^5)[4]$&$(5,1^4)[4]$&$(3^2,1^3)[2]$\\
11&$(2^4,1)[1]$&$(4,1^5)[5]$&$(2,1^7)[7]$&$(2^2,1^5)[2]$&$(3^2,1^3)[3]$\\
12&$(3,1^6)[2]$&$(9)[1]$&$(1^9)[2]$&$(8,1)[1]$&$(2,1^7)[3]$\\
13&$(7,1^2)[1]$&$(2^3,1^3)[3]$&$(1^9)[3]$&$(7,2)[1]$&$(1^9)[1]$\\
14&$(7,1^2)[2]$&$(4^2,1)[1]$&$(1^9)[4]$&$(6,3)[1]$&$(2,1^7)[2]$\\
15&$(2^2,1^5)[5]$&$(4,2,1^3)[1]$&$(1^9)[5]$&$(5,4)[1]$&$(3,2,1^4)[4]$\\
16&$(4,3,2)[1]$&$(4,2^2,1)[1]$&$(1^9)[8]$&$(2,1^7)[1]$&$(6,2,1)[1]$\\
\bottomrule
\end{tabular}
\caption{The sixteen five-cycles on $\Marked_9$.}\label{tab:markednine}
\end{table}

For $m=7$ and $N=12$, there are $77$ partitions, which give $132$ rows in the initial table. There are $686$
pairs below the Durfee square, and so $98$ rows are deleted. The remaining $34$ seven-cycles contain all the
$238$ marked partitions.

\section{Rank bijections for other integers}\label{other}

In this section, we prove Theorem~\ref{more}, Corollary~\ref{gar} and Corollary~\ref{copies}. Let $m=5$ or
$7$, and let $N$ be an arbitrary positive integer. As before, let $\kappa=(m-1)/2$, and let the classes
$\A_i$ be defined by~\eqref{classes} for the given integer $N$. We first extend Proposition~\ref{Uv}.

\subsection{A more general form of Proposition \ref{Uv}}

Let $\Lambda,\beta$ and $v$ be integers such that
\[
 \kappa<\Lambda<6,\qquad 1\le\beta\le\kappa,\qquad 1\le v\le\kappa.
\]
We consider the states of Subsection~\ref{sub:states} for these values of
$\Lambda$ and $\beta$. We note that the relations $N=mn+d_m$, $\Lambda=\kappa+2$ and
\eqref{beta} were used only in the proof of Lemma~\ref{nonsquare}. All the
other arguments in Section~\ref{intervals} require only the above inequalities.

\begin{prop}\label{extended}
Suppose that both integers
\[
 Q_0=(6-\Lambda)\bigl(\Lambda(24N-1)+6\beta^2\bigr),\qquad
 Q_1=Q_0+24\Lambda v^2
\]
are quadratic nonresidues modulo $m$. Then the construction in
Section~\ref{intervals} gives a bijection
\[
 U_{\Lambda,\beta,v}:
 \bigsqcup_{j=0}^{v-1}\A_{(1-\beta)/2+j}\longrightarrow
 \bigsqcup_{j=0}^{v-1}\A_{(1+\beta)/2+j},
\]
where the division by two is carried out in $\Z/m\Z$.
\end{prop}

\begin{proof}
It suffices to show that $\Pi(\lambda,s)\not\equiv0\pmod m$ for every
state. The identity~\eqref{nonsq2} holds in general. Eliminating $|\lambda|$
from~\eqref{Y4} and~\eqref{nonsq2} and using $E(z)\equiv4\Lambda N+\beta^2$,
we find that
\[
 4\Lambda\,\Pi(\lambda,s)\equiv
 \Lambda(24N-1)+6\beta^2-6x^2+\Lambda(w-x)^2\pmod m.
\]
Multiplying both sides by $6-\Lambda$ and completing the square, we obtain
\[
 4\Lambda(6-\Lambda)\,\Pi(\lambda,s)+\bigl((6-\Lambda)x+\Lambda w\bigr)^2
 \equiv Q_0+6\Lambda w^2\pmod m.
\]
By~\eqref{Y2}, we see that the right-hand side is congruent to $Q_0$ or $Q_1$.
If $\Pi(\lambda,s)$ were divisible by $m$, then $Q_0$ or $Q_1$ would be
a square modulo $m$, which contradicts the hypothesis. The remaining part of
Section~\ref{intervals} applies without change and gives a bijection from
$\{\lambda\in\PP(N):j_\beta(\lambda)<v\}$ to
$\{\lambda\in\PP(N):j_{-\beta}(\lambda)<v\}$. Recall that
$j_x(\lambda)=j$ is equivalent to $r(\lambda)\equiv(1-x)/2+j\pmod m$
for $0\le j<m$. This completes the proof.
\end{proof}

\subsection{Proof of Theorem \ref{more}}

The parameters that we need are listed in Table~\ref{parameters}. Since the quadratic
nonresidues are $2,3$ modulo $5$ and $3,5,6$ modulo $7$,
Proposition~\ref{extended} applies in every case. The last column is
obtained by the cancellation procedure~\eqref{cancel}. As in
Table~\ref{tab:Uv}, $[i_1,\ldots,i_t]$ denotes the union of the
indicated rank classes.

\begin{table}[!ht]
\centering\small
\begin{tabular}{@{}cccll@{}}
\toprule
$N$&$(\Lambda,\beta,v)$&$(Q_0,Q_1)$&$U_{\Lambda,\beta,v}$&$\overline U_{\Lambda,\beta,v}$\\
\midrule
$5n+1$&$(4,2,1)$&$(2,3)$&$[2]\to[4]$&$[2]\to[4]$\\
$5n+2$&$(4,1,2)$&$(3,2)$&$[0,1]\to[1,2]$&$[0]\to[2]$\\
\midrule
$7n$&$(5,2,1)$&$(5,6)$&$[3]\to[5]$&$[3]\to[5]$\\
$7n+1$&$(4,3,1)$&$(5,3)$&$[6]\to[2]$&$[6]\to[2]$\\
$7n+1$&$(5,2,2)$&$(6,3)$&$[3,4]\to[5,6]$&$[3,4]\to[5,6]$\\
$7n+2$&$(5,1,3)$&$(3,5)$&$[0,1,2]\to[1,2,3]$&$[0]\to[3]$\\
$7n+3$&$(4,1,2)$&$(6,5)$&$[0,1]\to[1,2]$&$[0]\to[2]$\\
$7n+3$&$(5,3,3)$&$(3,5)$&$[6,0,1]\to[2,3,4]$&$[6,0,1]\to[2,3,4]$\\
$7n+4$&$(5,1,1)$&$(5,6)$&$[0]\to[1]$&$[0]\to[1]$\\
$7n+4$&$(4,2,3)$&$(3,6)$&$[3,4,5]\to[5,6,0]$&$[3,4]\to[6,0]$\\
$7n+6$&$(5,3,2)$&$(6,3)$&$[6,0]\to[2,3]$&$[6,0]\to[2,3]$\\
\bottomrule
\end{tabular}
\caption{The bijections $U_{\Lambda,\beta,v}$ and $\overline U_{\Lambda,\beta,v}$,
with $Q_0,Q_1$ reduced modulo $m$.}\label{parameters}
\end{table}

In three cases, we have to pass from pairs of classes to single classes. To this end, we need the
following form of the matching in Subsection~\ref{sub:M}.

\begin{lemma}\label{pairmatch}
Let $a:A\to A'$, $b:B\to B'$ and $F:A\sqcup A'\to B\sqcup B'$ be
bijections between finite sets. Then the rules (M1) and (M2) give an
explicit bijection $B\to A$.
\end{lemma}

\begin{proof}
Consider the bipartite multigraph with black vertices $\lambda\in B$
and white vertices $\mu\in A$, whose edges are labeled by the elements of
$A\sqcup A'$. For a white vertex $\mu$, the first edge is $\mu$ and the second edge is $a(\mu)$. For a black
vertex $\lambda$, the first edge is $F^{-1}(\lambda)$ and the second edge is $F^{-1}(b(\lambda))$. Every
label occurs exactly once at the white vertices and exactly once at the black vertices. Since the rules (M1)
and (M2) use no other property of the graph, the assertion follows.
\end{proof}

We are now in a position to prove Theorem~\ref{more}.

\begin{proof}[Proof of Theorem \ref{more}]
Recall that conjugation $C$ maps $\A_i$ to $\A_{-i}$. For $N=5n+1$,
$5n+2$, $7n$, $7n+2$ and $7n+6$, the bijections follow from the last
column of Table~\ref{parameters} by taking inverses and composing with
$C$ on suitable classes. The same is true for $\A_1\to\A_2$ when
$N=7n+1$, for $\A_0\to\A_2$ when $N=7n+3$, and for $\A_0\to\A_1$ when
$N=7n+4$. For the remaining three bijections, we apply Lemma~\ref{pairmatch}
with $a=C$ in each case.

For $N=7n+1$, let $A=\A_3$, $B=\A_6$, $F=U_{5,2,2}$ and
$b=CU_{4,3,1}:\A_6\to\A_5$. We obtain a bijection $\A_6\to\A_3$.
Composing it with $C:\A_1\to\A_6$, we obtain a bijection $\A_1\to\A_3$.

For $N=7n+3$, let $g=\overline U_{4,1,2}:\A_0\to\A_2$. Following
$U_{5,3,3}$ by $g^{-1}$ on $\A_2$ and by the identity on $\A_3\sqcup\A_4$,
we obtain a bijection from $\A_6\sqcup\A_0\sqcup\A_1$ to
$\A_0\sqcup\A_3\sqcup\A_4$. By the cancellation procedure~\eqref{cancel}, this yields a
bijection $F:\A_1\sqcup\A_6\to\A_3\sqcup\A_4$. Let $A=\A_1$, $B=\A_3$
and $b=C$. We obtain a bijection $\A_3\to\A_1$, and we take its inverse.

For $N=7n+4$, let $A=\A_3$, $B=\A_0$, $F=\overline U_{4,2,3}$ and
$b=CU_{5,1,1}:\A_0\to\A_6$. We obtain a bijection $\A_0\to\A_3$. This completes the proof.
\end{proof}

\subsection{Proof of Corollary \ref{gar}}

The integers in Corollary~\ref{gar} form the seven residue classes in
Table~\ref{rows}. The table lists the integer $c$ in Corollary~\ref{copies}, an
integer $c'$ satisfying
\begin{equation}\label{rowc}
 N+c+c'\equiv0\pmod m,
\end{equation}
and a decomposition of $\Z/m\Z$ into rows.
\begin{table}[!ht]
\centering
\begin{tabular}{@{}cccl@{}}\toprule
$N$&$c$&$c'$&Rows\\\midrule
$5n+4$&0&1&$(0,1,2,-2,-1)$\\
$5n+1$&4&0&$(0),\ (1,2,-2,-1)$\\
$5n+2$&1&2&$(0,2,-2),\ (1,-1)$\\
\midrule
$7n+5$&0&2&$(0,1,2,3,-3,-2,-1)$\\
$7n+1$&6&0&$(0),\ (1,2,3,-3,-2,-1)$\\
$7n+3$&3&1&$(0,2,-2),\ (1,3,-3,-1)$\\
$7n+4$&5&5&$(0,1,3,-3,-1),\ (2,-2)$\\\bottomrule
\end{tabular}
\caption{The rows of rank classes.}\label{rows}
\end{table}

Let $f(x)=x(x-1)/2$ as in~\eqref{ranklabels}. Since $m$ is odd, the residue of
$f(x)$ modulo $m$ depends only on the residue of $x$ modulo $m$. By a direct calculation, each row $I$ in
Table~\ref{rows} satisfies
\begin{equation}\label{rowf}
 \sum_{i\in I}\bigl(f(i)+c'\bigr)\equiv0\pmod m.
\end{equation}
For example, for the first row of $N=7n+3$, the sum is
$f(0)+f(2)+f(-2)+3=0+1+3+3=7$.

\begin{proof}[Proof of Corollary \ref{gar}]
By Theorem~\ref{rankth}, Theorem~\ref{more} and conjugation, the
classes $\A_i$ with $i$ in a given row have the same size. Summing
\eqref{rowf} over the rows with these multiplicities, we obtain
\[
 \sum_{\lambda\in\PP(N)} f(r(\lambda))\equiv-c'p(N)\pmod m.
\]
The bijections in Lemma~\ref{celllemma}, Lemma~\ref{Glemma} and Lemma~\ref{doublelemma}
hold for every $N\ge1$. Thus, counting the sets in~\eqref{rowsets}, we have
\[
 \spt(N)=\#\Double_N=\#\Equal_N-\#\Below_N
 =Np(N)-\sum_{\lambda\in\PP(N)}f(r(\lambda)).
\]
By~\eqref{rowc}, we deduce that $\spt(N)\equiv(N+c')p(N)\equiv-cp(N)\pmod m$.
Multiplying both sides by $12$, we obtain~\eqref{garcong}. This completes the proof.
\end{proof}

\subsection{Proof of Corollary \ref{copies}}

To prove Corollary~\ref{copies}, we replace the initial table~\eqref{initialH}, which is formed from the
crank cycles, by a table in which each row belongs to a single partition.

\begin{proof}[Proof of Corollary \ref{copies}]
Let $I$ be a row of Table~\ref{rows}, and let $i_0$ be its first entry.
By Theorem~\ref{rankth} and Theorem~\ref{more}, there are bijections
$\phi_i:\A_{i_0}\to\A_i$ for the entries $i$ of $I$ with $0\le i\le\kappa$,
where $\phi_{i_0}=\id$. For $N=mn+d_m$, let $\phi_i=\psi_i$.
Define $\phi_{-i}=C\phi_i$ for the entries $i$ of $I$ with $1\le i\le\kappa$. For each
$\nu\in\A_{i_0}$, we form the list $(\phi_i(\nu))_{i\in I}$ in the order
given in the table. Then every partition occurs in exactly one position
of exactly one list.

\rulehead{Step 1} Let $T=N+c+c'$, which is divisible by $m$ by~\eqref{rowc}.
For each $\lambda\in\PP(N)$ in decreasing lexicographic order, we arrange
the pairs $(\lambda,1),\ldots,(\lambda,T)$ in $T/m$ consecutive rows of
length $m$. For $1\le v\le N$, we replace $(\lambda,v)$ by
$F_{\rm cell}^{-1}(\lambda,v)$. The pairs $(\lambda,N+j)$ with
$1\le j\le c$ are called the copies of $\lambda$, and the remaining $c'$ pairs
are called its auxiliary copies. By Lemma~\ref{celllemma}, the resulting table
contains each element of $\Equal_N$, each copy and each auxiliary copy
exactly once.

\rulehead{Step 2} We consider the rows $I$ in the order shown in Table~\ref{rows} and the partitions
$\nu$ in decreasing lexicographic order. For each list and for each entry $\lambda$ of this list in order, we
write down the elements $G(\lambda,1),\ldots,G(\lambda,f(r(\lambda)))$, followed by the auxiliary
copies of $\lambda$. By~\eqref{rowf}, the number of objects obtained from
the list is divisible by $m$. We divide them into consecutive blocks of $m$.
By Lemma~\ref{Glemma}, the blocks contain each element of $\Below_N$
and each auxiliary copy exactly once.

\rulehead{Step 3} We delete these blocks as in Step~3 of Section~\ref{marked}.
Since the proof of Lemma~\ref{deletion} uses only the disjointness of the blocks,
the remaining rows have $m$ entries each and contain each
element of $\Double_N$ and each copy exactly once.

\medskip
We now apply $\Delta^{-1}$ to the entries in $\Double_N$, and identify the copy $(\lambda,N+j)$ with
$(\lambda,j)$. By Lemma~\ref{doublelemma}, the remaining rows contain each element of~\eqref{copiesset}
exactly once. The required permutation maps each entry to the next entry in its row and maps the last entry to
the first. This completes the proof.
\end{proof}

If $N=5n+1$ or $N=7n+1$, then $c=m-1$, and the result can be stated
without copies. For each $\lambda\in\PP(N)$, the marked partition
$\lambda[1]$ and the $m-1$ copies of $\lambda$ form a block of $m$ objects.
Deleting these blocks by the same interchanges, we obtain cycles of length $m$ on the set
\[
 \{\lambda[u]:\lambda\in\PP(N),\ 2\le u\le\nu(\lambda)\},
\]
which has $\spt(N)-p(N)$ elements.

\examplehead
Let $m=7$ and $N=3$, so that $c=3$, $c'=1$ and $T=7$. Let
$(A,B,D)=((1^3),(2,1),(3))$. We write $A_{st}$ for $(A,s,t)$ as in
Subsection~\ref{markedexamples}. Moreover, we write $A^1,A^2,A^3$ for the copies of $A$
and $A^*$ for the auxiliary copy, and use the same notation for $B$ and $D$.
The initial table is given by
\[
 \begin{array}{c|ccccccc}
 D&A_{11}&A_{12}&A_{13}&D^1&D^2&D^3&D^*\\
 B&A_{22}&A_{23}&B_{22}&B^1&B^2&B^3&B^*\\
 A&A_{33}&B_{11}&D_{11}&A^1&A^2&A^3&A^*
 \end{array}
\]
The ranks of $B,D,A$ are $0,2,-2$, respectively. They form the only nonempty list,
and the numbers $f(r(\lambda))$ are $0,1,3$. Thus we obtain the single block
\[
 (B^*,B_{22},D^*,A_{22},A_{23},A_{33},A^*).
\]
After the interchanges, the second row is deleted. Applying $\Delta^{-1}$,
we obtain the two seven-cycles
\[
 \begin{gathered}
 \bigl((1^3)[1],(1^3)[2],(1^3)[3],D^1,D^2,D^3,B^2\bigr),\\
 \bigl(B^3,(2,1)[1],(3)[1],A^1,A^2,A^3,B^1\bigr),
 \end{gathered}
\]
which contain the $\spt(3)=5$ marked partitions and the three copies of
each of the three partitions of $3$.

\section{Concluding remarks}\label{conclusion}

In Section~\ref{fiveproof}, the choice of the two endpoint sets is separated from the local operations on
partitions. Once the color weights are chosen, the only new arithmetic step is the pairing of
the remaining pairs $(x,y)$ for $N\equiv1,2\pmod5$. In Section~\ref{marked}, the initial rows are given by the
crank cycles, and the rank cycles determine the entries which are deleted together. In Section~\ref{other},
we use a different initial table, and so only the rank is needed.

It should be noted that the interchanges in Step~3 may change the column of a remaining entry. Hence we do not
identify the column index in~\eqref{markrel} with the spt-crank of Chen, Ji and Zang~\cite{CJZ1}. It would be
interesting to find a rule which gives the successor of a marked partition without constructing the full
table. It would also be interesting to construct cycles which increase this spt-crank by one modulo $m$.

\bigskip
\noindent\textbf{AI disclosure.} The authors developed the central mathematical idea.
The authors used AI to check aspects of the proof and example calculations,
and to assist with literature searches and manuscript editing.
The authors take full responsibility for the mathematical arguments and the final text.

\appendix
\section{Numerical verification}\label{appendix}

In this appendix, we collect the numerical verifications, which are independent of the proofs.

\rulehead{The rank} We enumerated the admissible lists, and used~\eqref{positive} to bound $x$, $d$ and $w$
before enumerating the partitions. When $m=5$, there are $64$, $1{,}056$, $8{,}000$, $44{,}104$ and
$199{,}240$ states for $N=4,9,14,19,24$, respectively. When $m=7$, there are $184$, $4{,}016$, $41{,}192$ and
$294{,}576$ states for $N=5,12,19,26$, respectively. Here we consider all $v$ with $1\le v\le\kappa$ and
include the terminal states. For all $592{,}432$ states, we have checked that
$\Pi(\lambda,s)\not\equiv0\pmod m$, that $J$ and $K$ are involutive and reverse the sign, and that the
terminal states are given by~\eqref{rankend}. The relations in Theorem~\ref{rankth} have also been checked for
the partitions of $4,9,\ldots,34$ when $m=5$ and for the partitions of $5,12,\ldots,33$ when $m=7$.

\rulehead{The crank} We have checked the increment of the crank, the uniqueness of the output and the reverse
path in the following cases. We considered all $660$ partitions of $4,9,14,19$ for $m=5$, all $84$ partitions
of $5,12$ for $m=7$, and all $11$ partitions of $6$ for $m=11$. For $N=19$
alone, the paths~\eqref{crankpath} consist of $15{,}405{,}158$ steps in total. Lemma~\ref{paths} guarantees
the termination of the procedure, but it does not provide a polynomial bound on the number of steps.

\rulehead{A longer path} Let $m=7$, $N=12$ and $\lambda=(5,2^2,1^3)$, so that $\crk(\lambda)=-2$. The
path~\eqref{crankpath} consists of $12{,}693$ steps, and the color is equal to $5$ throughout the path. It
contains applications of (S1) and (L2), which do not occur in the examples of Section~\ref{crankexamples}.
Before Step~29, the only nonempty partitions are $A_2=(3)$, $A_3=(5,3)$ and $A_4=(1)$, and all marks are zero.
We have $(\tau_0,h_0)=((2),1)$. By (S1), the part $2$ is moved from $\tau_0$ to $A_0$, and the decoding of
$(\emp,1)$ gives $A_2^*=(1)$, $A_5^*=\emp$ and $e^*=0$. Before Step~812, we have $D=(1)$, $M=\emp$ and
$P=(4,4,1^3)$, so that $k=0$ and $P'=(5,2,2,2)$. By (L2), the part $1$ is moved from $D$ to $P'$, which yields
$P^*=(5,4,1^3)$.

The path contains $6{,}347$ applications of $R$, namely, $4{,}322$ of (R1), $1{,}497$ of (R2), $492$ of (S1)
and $36$ of (S2). Moreover, it contains $6{,}346$ applications of $L$, namely, $20$ of (L0), $6{,}298$ of
(L1)(c), one of (L2), $24$ of (L3) and three of (L4). The last state has $e=1$, and its only nonempty
partition is $P=(2^5,1^2)$, whose conjugate is $(7,5)$. Hence $\Phi_5((5,2^2,1^3))=(7,5)$, whose crank is
seven.

\rulehead{Marked partitions}
For each case in Table~\ref{tab:checks}, we generated the cycles of $S$ and $T_c$
and carried out Steps~1--4 of Section~\ref{marked}. We checked the inverse maps of
$F_{\rm cell}$ and $\Delta$. We also checked that the deleted blocks cover $\Below_N$ exactly, and that each
marked partition occurs exactly once. Moreover, for every marked partition, the first return under
$\Omega_m$ occurs at step $m$.

\begin{table}[!ht]
\centering\small
\begin{tabular}{@{}rrrrrrrrr@{}}\toprule
$m$&$N$&$p(N)$&$\#\Equal_N$&$\#\Below_N$&Initial rows&Deleted&Cycles&$\spt(N)$\\\midrule
5&4&5&20&10&4&2&2&10\\
5&9&30&270&190&54&38&16&80\\
5&14&135&1890&1450&378&290&88&440\\\midrule
7&5&7&35&21&5&3&2&14\\
7&12&77&924&686&132&98&34&238\\\bottomrule
\end{tabular}
\caption{Row counts for the cycles on marked partitions.}\label{tab:checks}
\end{table}

\rulehead{Crank classes modulo five}
By direct enumeration of the partitions, we have verified all five rows of
\eqref{fiveeq} for $0\le N\le25$. Moreover, for each $2\le N\le12$, we
traced every path from a positive endpoint, checked the sign at each
step, and retraced the path from its negative endpoint. In each case,
the images exhausted the negative endpoints without repetition.
For $N\equiv4\pmod5$, this was checked separately for all five
choices of $i$.

\rulehead{Other integers} For the parameters in Table~\ref{parameters}, we considered all $30{,}880$ states with
$N\le17$ when $m=5$ and $N\le14$ when $m=7$. We have checked that $\Pi(\lambda,s)\not\equiv0\pmod m$, that $J$
and $K$ are involutive, and that the terminal states are given by~\eqref{rankend}.
The bijections in Theorem~\ref{more} have been checked for $N\le22$ when
$m=5$ and for $N\le20$ when $m=7$. The cycles in Corollary~\ref{copies}
have been constructed for all admissible $N\le18$.

\end{document}